\documentclass[11pt]{amsart}

\usepackage[square,compress,comma, numbers,sort]{natbib}
\usepackage[colorlinks=true, citecolor=red, linkcolor=blue]{hyperref}
\usepackage{amsfonts,mathtools}
\usepackage{graphicx}

\allowdisplaybreaks[4]

\usepackage{amsmath}
\usepackage{bbm}
\usepackage{amssymb}
\usepackage{mathtools}
\usepackage[dvipsnames]{xcolor}

\usepackage{mathrsfs}
\usepackage[scr=rsfs,cal=boondox]{mathalfa}

\usepackage{color}

\definecolor{c20}{rgb}{0.,0.7,0.}
\definecolor{c30}{rgb}{0.,0.,1.}
\definecolor{c40}{rgb}{1,0.1,0.7}
\definecolor{c50}{rgb}{1,0,0}
\definecolor{c60}{rgb}{1,0.9,0.1}

\newcommand{\abs}[1]{\left\lvert #1 \right\rvert}

\newcommand{\norm}[1]{\lVert #1 \rVert}
\newcommand{\sprod}[1]{\langle#1\rangle}

\newcommand{\E}[1]{\mathbb{E}\left\{ #1\right\}}
\newcommand{\Var}[1]{\operatorname{Var}\left(#1\right)}

\newcommand{\COM}[1]{\iffalse #1 \fi}

\newcommand{\pk}[1]{\mathbb{P} \left\{ #1 \right \} }

\newcommand{\R}{\mathbb{R}}

\newcommand{\N}{\mathbb{N}}
\newcommand{\D}{\mathbb{D}}
\newcommand{\Z}{\mathbb{Z}}

\newtheorem{theo}{Theorem}[section]

\newtheorem{lem}[theo]{Lemma}

\newtheorem{example}[theo]{Example}

\newtheorem{remark}[theo]{Remark}

\newtheorem{corollary}[theo]{Corollary}

\newcommand{\prooftheo}[1]{\textsc{\bf Proof of Theorem} \ref{#1}:}

\newcommand{\prooflem}[1]{\textsc{\bf Proof of Lemma} \ref{#1}:}

\newcommand{\proofExamp}[1]{\textsc{\bf Proof of Example} \ref{#1}:}

\def\td{\text{\rm d}}

\newcommand{\QED}{\hfill $\Box$}

\usepackage{geometry}
\newcommand{\vk}[1]{\boldsymbol{#1}}

\begin{document}

\title[Degree fluctuations in 
dynamic scale-free percolation]
{Degree fluctuations in the dense regime of
dynamic scale-free percolation}
\author[R.S. Hazra]{Rajat Subhra Hazra}
\email{r.s.hazra@math.leidenuniv.nl}
\author[N. Kriukov]{Nikolai Kriukov}
\email{n.kriukov@uva.nl}
\author[M. Mandjes]{Michel Mandjes}
\email{m.r.h.mandjes@math.leidenuniv.nl}
\author[M. Otto]{Moritz Otto}
\email{m.f.p.otto@math.leidenuniv.nl}

\date{\today}

\begin{abstract}
   We study two stationary dynamic versions of a long-range inhomogeneous random graph on $\mathbb Z^d$. The two models have the same distribution at each fixed time but differ fundamentally in their temporal dynamics. In the first model, the vertex labels and all edges are refreshed simultaneously at the epochs of a Poisson process. In the second model, the vertex labels remain fixed.
Conditional on these labels, the edges evolve independently
as stationary two-state Markov chains. We study the degree process of the origin restricted to a growing ball. In the dense regime, where the degree diverges, we establish laws of large numbers and functional central limit theorems under explicit assumptions on the connection probabilities. The limiting processes reveal a qualitative difference between the two renewal mechanisms. Under joint graph renewal, the fluctuation limit is a piecewise constant process with a fresh mark at each
Poisson renewal epoch. Given the label of the origin at
its epoch, each mark is centered Gaussian. Under independent edge renewal, the limit is the sum of a time-independent Gaussian component and a stationary Ornstein--Uhlenbeck component, with coefficients depending on the label of the origin. Conditional on this label the limit is Gaussian, whereas its unconditional law can be a Gaussian mixture. For scale-free percolation with Pareto-distributed vertex labels,
we identify a phase transition at the finite-mean threshold.
Below this threshold, the frozen vertex labels contribute a
positive fraction of the limiting conditional variance, determined
solely by the tail exponent. At and above the threshold, only
the dynamic edge component survives on the central-limit scale.
\end{abstract}

\maketitle

\section{Introduction}\label{sec:introduction}
In this paper, we consider two stationary dynamic versions of
long-range inhomogeneous random graphs on the $d$-dimensional integer
lattice, evolving over a finite time interval $[0,T]$.

\medskip

The dynamics of the first model are defined as follows. At time $t=0$,
we assign to each vertex $\vk x\in\Z^d$ an iid label
$W_{\vk x}(0)$. Given these labels, we construct the initial graph
$G(0)$, whose vertex set is $\Z^d$, by connecting each pair of distinct
vertices $\vk x,\vk y\in\Z^d$ independently with probability
\[
\mathrm{P}_{d}\bigl(\norm{\vk x-\vk y},
W_{\vk x}(0),W_{\vk y}(0)\bigr).
\]
Thus, the connection probability depends on the distance between the
two vertices in $\R^d$ and on their respective labels, and the edges
are conditionally independent given the labels.
The graph remains unchanged for an independent exponential time
$\tau_1$, so that $G(t)=G(0)$ for $0\leq t<\tau_1$. At time
$\tau_1$, we generate a fresh collection of iid labels
$(W_{\vk x}(1))_{\vk x\in\Z^d}$ and construct a new graph according
to the same rule. In particular, $G(\tau_1)$ is independent of
$G(0)$ and has the same distribution. The procedure is then repeated
after successive independent exponential holding times. Thus, the
graph is successively replaced by independent copies with the same
distribution.

\medskip

We now introduce the second model. At time $t=0$, we again assign
iid labels $(\mathcal{W}_{\vk x})_{\vk x\in\Z^d}$ to the vertices
and construct the initial graph using these labels. 
The vertex labels remain fixed over time. Conditional on
these labels, the edges evolve independently as stationary
two-state Markov chains.  More precisely,
to each unordered pair of distinct vertices $\{\vk x,\vk y\}$ we
associate a stationary Markov indicator process
$\mathcal{a}_{\vk x,\vk y}(\cdot)$ on $[0,T]$ such that, for every
$t\in[0,T]$, conditionally on the labels,
\[
\mathbb P\bigl(\mathcal{a}_{\vk x,\vk y}(t)=1
\mid(\mathcal W_{\vk z})_{\vk z\in\Z^d}\bigr)
=
\mathrm{P}_{d}\bigl(\norm{\vk x-\vk y},
\mathcal{W}_{\vk x},\mathcal{W}_{\vk y}\bigr).
\]
Conditionally on the labels $(\mathcal{W}_{\vk x})_{\vk x\in\Z^d}$,
these processes are mutually independent for distinct unordered
pairs. The graph $\mathcal{G}(t)$ at time $t\in[0,T]$ has vertex
set $\Z^d$, with an edge between $\vk x$ and $\vk y$ if and only
if $\mathcal{a}_{\vk x,\vk y}(t)=1$.

\medskip

Building on the work of
\cite{deijfen2013scale, bhattacharjee2022large}, in this paper we
focus on the degree process $D_{u}(\cdot)$ (and
$\mathcal{D}_u(\cdot)$, respectively) of the vertex
$\vk 0\in\Z^d$ in the dynamic graph $G(\cdot)$ (and
$\mathcal{G}(\cdot)$, respectively), restricted to the ball of radius
$u$. Our goal is to describe the asymptotic behaviour of these processes
as $u$ tends to infinity. For the corresponding static model, it is
known that in the sparse regime the degree of $\vk 0$ is almost surely
finite; see, for example, \cite{deijfen2013scale}. We therefore focus
on the dense regime, in which the degree of $\vk 0$ is almost surely
infinite at any fixed time.

Our main example is scale-free percolation, introduced by Deijfen,
van der Hofstad and Hooghiemstra~\cite{deijfen2013scale}, with
connection probability
\begin{align*}
\mathrm P_d(r,\omega_1,\omega_2)
=1-\exp\{-\lambda\omega_1\omega_2/r^\alpha\}.
\end{align*}
In the locally finite parameter regimes considered
in~\cite{deijfen2013scale}, this model exhibits power-law degree tails
and non-trivial percolation and distance behaviour. Related questions
for inhomogeneous long-range percolation were studied by Deprez, Hazra
and W\"uthrich~\cite{deprez2015inhomogeneous}. Heydenreich, Hulshof and
Jorritsma~\cite{heydenreich2017structures} established structural
results for the supercritical graph, while van der Hofstad and
Komj\'athy~\cite{van2017explosion} investigated explosion and weighted
distances.

The degree distribution and its extremes form another line of
research. Bhattacharjee and Schulte~\cite{bhattacharjee2022large}
proved limit theorems for large degrees in a class of scale-free
inhomogeneous random graphs that includes spatial models. More recent
work has examined other observables of scale-free percolation. Cipriani
and Salvi~\cite{cipriani2021scale} obtained mixing-time bounds for
simple random walks on a one-dimensional torus and described their
dependence on the model parameters. Cipriani, Hazra, Malhotra and
Salvi~\cite{cipriani2025spectrum} and Hazra and
Malhotra~\cite{hazra2025laplacian} studied the limiting empirical
spectral distributions of the centered adjacency and Laplacian
matrices, respectively, for a truncated-product version of scale-free
percolation on a discrete torus. Barnier, Hoscheit, Salvi and
Vergu~\cite{barnier2025contact} studied extinction times of the
contact process on finite restrictions of scale-free percolation.
While these works address a range of observables, our focus is on the
truncated degree viewed as a process in time.

Dynamic random graphs have also attracted considerable interest from
the perspective of limit theorems. In a pioneering contribution to
the limit theory of dynamic random graphs, Mandjes, Starreveld, Bekker
and Spreij~\cite{mandjes2019dynamic} introduced two classes of dynamic
Erd\H{o}s--R\'enyi graphs, with edge transition rates governed either
by an external regime process or by periodic resampling. For these
models, they derived scaling limits for the edge-count process.
Braunsteins, den Hollander and
Mandjes~\cite{braunsteins2023sample} established a sample-path large
deviation principle for the empirical graphon of a dynamic
Erd\H{o}s--R\'enyi graph in which edges switch independently at fixed
rates. Functional central limit theorems have been established for its
principal eigenvalue by Hazra, Kriukov and
Mandjes~\cite{hazra2024principle} and for simultaneous subgraph counts
by the same authors~\cite{hazra2025subgraphs}. Hazra, Kriukov, Mandjes
and Otto~\cite{hazra2025connection} proved a functional central limit
theorem for subgraph counts in a dynamic random connection model. In
contrast to these settings, our model has spatially varying edge
probabilities and, for the degree of $\vk 0$, a common random label
$\mathcal W_{\vk 0}$ that enters the probabilities of all edges
incident to that vertex.

\medskip

The remainder of the paper is organized as follows. In
Section~\ref{sec:model}, we introduce the two dynamic random graph
models considered in this work. Section~\ref{sec:mainres} presents our
main results for both models. In Section~\ref{sec:examples}, we discuss
several examples illustrating the scope of our results.
Section~\ref{sec:proof_main} is devoted to the proofs of the main
results, while Section~\ref{sec:lem_proof} contains the proofs of the
auxiliary results.

\section{Models}\label{sec:model}

In this section, we formally define the two models introduced in
Section~\ref{sec:introduction}. Before giving the precise constructions,
we briefly describe the difference between their resampling mechanisms.
In Model~I, the entire graph is renewed at the jump times of a single
Poisson process: all vertex labels are resampled simultaneously and,
given the new labels, all edges are generated afresh. Successive graphs
are therefore independent copies of the same static random graph. In
Model~II, by contrast, the vertex labels are sampled once and remain
fixed over time. Conditional on these labels, each edge has its own
independent renewal mechanism and is resampled at the jump times of its
own Poisson process. Thus, although the two models have the same static
graph distribution at each fixed time, their temporal dependence is
fundamentally different: Model~I has simultaneous global resampling,
whereas Model~II has asynchronous local resampling.

We begin by specifying the connection probability function and the
assumptions it is required to satisfy. In the sequel, $\smash{\Theta}$
denotes the distribution of the vertex labels, and
$\smash{\mathbb{S}_{\Theta}}$ its support. For $r>0$ and
$\smash{\omega_1,\omega_2\in\mathbb{S}_{\Theta}}$, let
\[
\mathrm{P}_{d}(r,\omega_1,\omega_2)
\]
denote the connection probability between two vertices at distance
$r$ with respective labels $\omega_1$ and $\omega_2$. Thus,
$\smash{\mathrm{P}_{d}}$ is a function from
$\smash{(0,\infty)\times\mathbb{S}_{\Theta}\times
\mathbb{S}_{\Theta}}$ to $[0,1]$. We require $\smash{\mathrm{P}_{d}}$
to be jointly measurable. Throughout, $\smash{\|\cdot\|}$ denotes the
Euclidean norm, and
\[
\nu_d:=\frac{2\pi^{d/2}}{\Gamma(d/2)}
\]
is the surface measure of the unit sphere in $\mathbb{R}^d$ (with
$\nu_1=2$). For $\smash{\omega\in\mathbb{S}_{\Theta}}$, define
\[
f_\omega(r):=\mathbb{E}\big[\mathrm{P}_d(r,\omega,\theta)\big],
\]
where $\theta$ is a random variable with distribution $\Theta$.
Unless stated otherwise, all assumptions and conclusions indexed by a
label are understood to hold for $\Theta$-almost every label.

Throughout the paper, we assume that the pair
$\smash{(\Theta,\mathrm{P}_d)}$ satisfies the following conditions:

\begin{enumerate}
    \item[\textbf{P1}]
    For any $\smash{\omega_1,\omega_2\in\mathbb{S}_{\Theta}}$, the
    function
    $\smash{r\mapsto\mathrm{P}_d(r,\omega_1,\omega_2)}$ is
    non-increasing. Moreover, for every $r>0$,
    \[
    \mathrm{P}_d(r,\omega_1,\omega_2)
    =
    \mathrm{P}_d(r,\omega_2,\omega_1).
    \]

    \item[\textbf{P2}]
    There exists a measurable function
    $\smash{\mathrm{H}\colon[0,\infty)\to[0,\infty)}$, with
    $\smash{\mathrm{H}(u)>0}$ for $u>0$ and
    \[
    \lim_{u\to\infty}\mathrm{H}(u)=\infty,
    \]
    such that, for every $\smash{\omega\in\mathbb{S}_{\Theta}}$,
    there exists a finite non-negative constant
    $\smash{{\tt K}_{\omega}}$ satisfying
    \[
    \lim_{u\to\infty}
    \frac{1}{\mathrm{H}(u)}
    \int_0^u r^{d-1}
    \mathbb{E}\big[\mathrm{P}_d(r,\omega,\theta)\big]
    \,\mathrm{d}r
    =
    {\tt K}_{\omega}.
    \]

    % \item[\textbf{P3}]
    % For every $\smash{\omega\in\mathbb{S}_{\Theta}}$, there exists a
    % finite non-negative constant $\smash{{\tt M}_{\omega}}$ such that
    % \[
    % \lim_{u\to\infty}
    % \frac{1}{\mathrm{H}(u)}
    % \int_0^u r^{d-1}
    % \bigl(\mathbb{E}[\mathrm{P}_d(r,\omega,\theta)]\bigr)^2
    % \,\mathrm{d}r
    % =
    % {\tt M}_{\omega}.
    % \]
\end{enumerate}

\begin{remark}\label{rem:M_limit}
Under Assumptions~\textbf{P1} and~\textbf{P2}, define
\[
    \ell_\omega:=\lim_{r\to\infty}f_\omega(r),
    \qquad
    {\tt M}_\omega:=\ell_\omega{\tt K}_\omega.
\]
The limit defining $\ell_\omega$ exists by Assumption~\textbf{P1},
since $f_\omega$ is non-increasing and takes values in $[0,1]$.
Then
\begin{align*}
    \lim_{u\to\infty}
    \frac{1}{\mathrm H(u)}
    \int_0^u r^{d-1}f_\omega(r)^2\,\td r
    ={\tt M}_\omega.
\end{align*}
In particular, $0\le {\tt M}_\omega\le {\tt K}_\omega$, and
${\tt M}_\omega=0$ whenever $f_\omega(r)\to0$ as $r\to\infty$.

Indeed, fix $\omega\in\mathbb S_\Theta$ for which
Assumptions~\textbf{P1} and~\textbf{P2} hold, and let
$\varepsilon>0$. Choose $R>0$ such that
$0\le f_\omega(r)-\ell_\omega\le\varepsilon$ for all $r\ge R$.
For $u\ge R$,
\begin{align*}
    0
    &\le
    \frac{1}{\mathrm H(u)}
    \int_0^u r^{d-1}
        f_\omega(r)\bigl(f_\omega(r)-\ell_\omega\bigr)
    \,\td r\\
    &\le
    \frac{R^d}{d\,\mathrm H(u)}
    +\frac{\varepsilon}{\mathrm H(u)}
    \int_0^u r^{d-1}f_\omega(r)\,\td r.
\end{align*}
Taking the limit superior as $u\to\infty$ and using
Assumption~\textbf{P2} bounds the right-hand side by
$\varepsilon{\tt K}_\omega$. Letting $\varepsilon\downarrow0$
therefore gives
\[
    \frac{1}{\mathrm H(u)}
    \int_0^u r^{d-1}
        \bigl(f_\omega(r)^2-\ell_\omega f_\omega(r)\bigr)
    \,\td r
    \longrightarrow0.
\]
The asserted limit now follows from Assumption~\textbf{P2}.
\end{remark}

\subsection{Model I: joint graph renewal.}

We begin by constructing the probability space on which the dynamics
of the model are defined. To this end, we introduce three mutually
independent collections of random elements. First, let
\[
\bigl(W_{\vk x}(n)\bigr)_{\vk x\in\Z^d,\,n\in\N_0}
\]
be a collection of iid random variables with distribution $\Theta$.
These random variables represent the labels assigned to the vertices
at successive renewal times. Second, let
\[
\bigl(U_{\vk x,\vk y}(n)\bigr)_{
\vk x,\vk y\in\Z^d,\,\vk x\neq\vk y,\,n\in\N_0}
\]
be a collection of iid random variables, each uniformly distributed
on $[0,1]$. These variables are indexed by unordered pairs of distinct
vertices, and we use the convention
$U_{\vk y,\vk x}(n)=U_{\vk x,\vk y}(n)$.

Finally, let $J(\cdot)$ be a Poisson process with rate $\mu>0$,
independent of both collections, and denote its successive jump times
by
\[
0<\tau_1<\tau_2<\cdots.
\]
We set $\tau_0:=0$. Thus,
$\tau_1,\tau_2-\tau_1,\tau_3-\tau_2,\ldots$ are iid exponential
random variables with rate $\mu$, and
$J(t)=n$ for $\tau_n\leq t<\tau_{n+1}$.

Since the random variables and the Poisson process introduced above
form a countable collection of random elements, they can be defined
jointly on a probability space $(\Omega,\mathcal{F},\mathbb{P})$ so
that they are mutually independent and have the prescribed
distributions. Here, $\mathcal{F}$ is the smallest $\sigma$-algebra
with respect to which all these random elements are measurable, and
$\mathbb{P}$ is the corresponding probability measure.

We can now formally define the dynamic random graph $G(t)$ for
$t\in[0,T]$. The vertex set of $G(t)$ is $\Z^d$. For any two
distinct vertices $\vk x,\vk y\in\Z^d$, we declare that an edge
between them is present at time $t$ if and only if
\begin{align*}
    U_{\vk x,\vk y}\bigl(J(t)\bigr)
    <
    \mathrm{P}_{d}\left(
        \norm{\vk x-\vk y},
        W_{\vk x}\bigl(J(t)\bigr),
        W_{\vk y}\bigl(J(t)\bigr)
    \right).
\end{align*}
Equivalently, on the interval $[\tau_n,\tau_{n+1})$ the graph is
constructed from the labels
$\smash{(W_{\vk x}(n))_{\vk x\in\Z^d}}$ and the uniform random
variables
$\smash{(U_{\vk x,\vk y}(n))_{\vk x\neq\vk y}}$.
At every renewal time $\tau_n$, all vertex labels and all uniform
random variables associated with pairs of distinct vertices are
refreshed simultaneously. The entire graph is therefore replaced by
a fresh independent copy having the same distribution, and remains
unchanged until the next renewal time.

For later use, we introduce the edge indicator processes. For any
$\vk x,\vk y\in\Z^d$ and $t\in[0,T]$, let
$a_{\vk x,\vk y}(t)$ denote the indicator that the edge between
$\vk x$ and $\vk y$ is present in $G(t)$. Thus, we set
$a_{\vk x,\vk x}(t)=0$ for every $\vk x\in\Z^d$, and, for distinct
vertices $\vk x,\vk y\in\Z^d$,
\begin{align*}
    a_{\vk x,\vk y}(t)
    &:=
    \mathbb{I}\left(
        U_{\vk x,\vk y}\bigl(J(t)\bigr)
        <
        \mathrm{P}_{d}\left(
            \norm{\vk x-\vk y},
            W_{\vk x}\bigl(J(t)\bigr),
            W_{\vk y}\bigl(J(t)\bigr)
        \right)
    \right).
\end{align*}
By construction, $a_{\vk x,\vk y}(t)=1$ if and only if the edge
between $\vk x$ and $\vk y$ is present in $G(t)$, and
$a_{\vk x,\vk y}(t)=0$ otherwise.

In addition to the probability space
$(\Omega,\mathcal{F},\mathbb{P})$ used to construct the dynamic graph,
we introduce a separate auxiliary probability space
$(\Omega_{\star},\mathcal{F}_{\star},\mathbb{P}_{\star})$.
On this space, let $J_{\star}(\cdot)$ be a Poisson process with rate
$\mu$, let
$\smash{(W_{\star}(n))_{n\in\N_0}}$
be a collection of iid random variables with distribution $\Theta$,
and let
$\smash{(Z_n)_{n\in\N_0}}$
be a collection of iid standard normal random variables. We assume
that all these random elements are mutually independent. For
$v\geq 0$ and $n\in\N_0$, define
\[
\xi_v(n):=\sqrt{v}\,Z_n.
\]
In particular, for each fixed $n$, the random variable $\xi_v(n)$ is
measurable as a function of $v$, has a centered normal distribution
with variance $v$, and satisfies $\xi_0(n)=0$.

\begin{figure}[t]
    \centering
    \includegraphics[width=\textwidth]{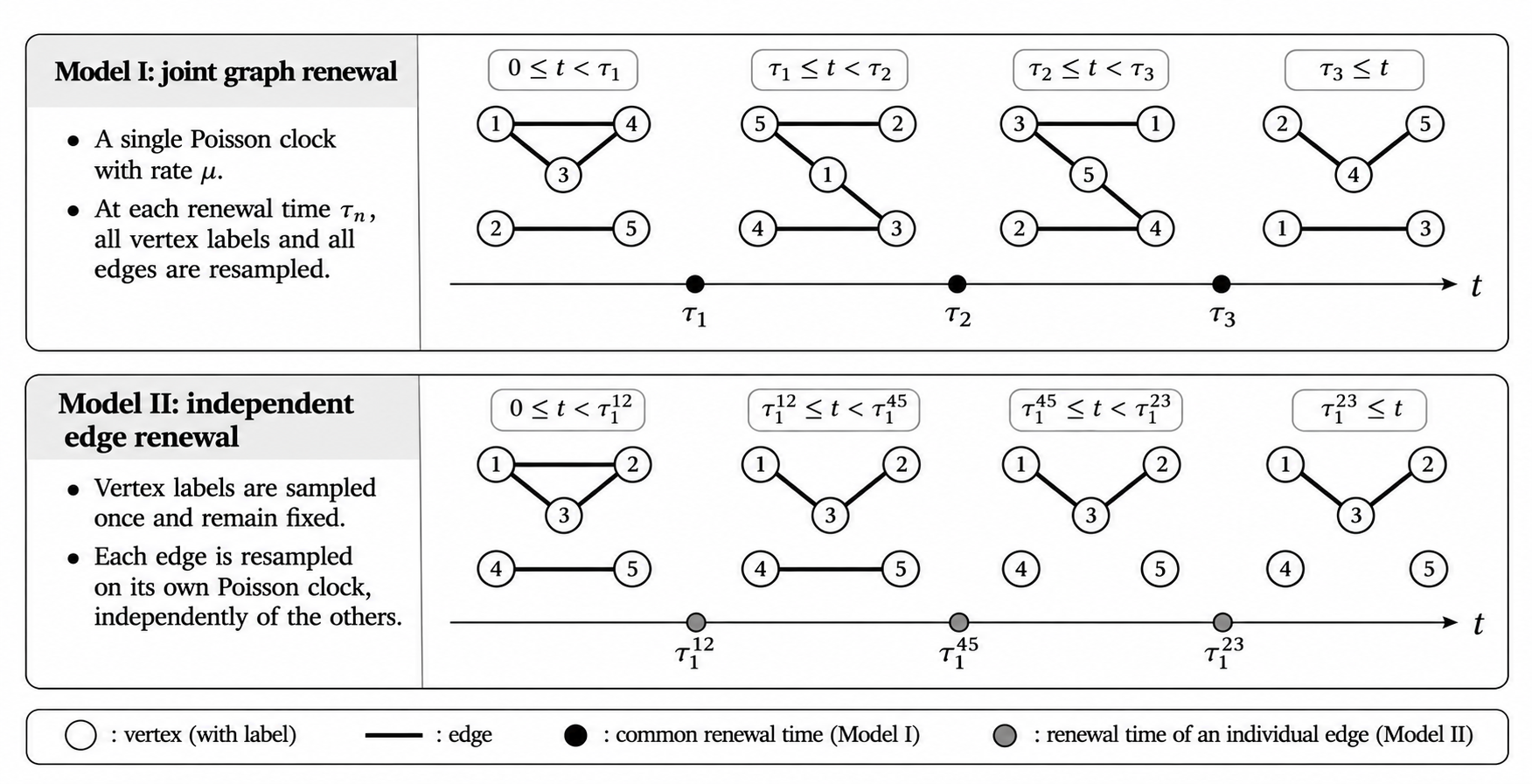}
    \caption{Schematic illustration of the two graph dynamics. In
    Model~I, the vertex labels and all edges are renewed simultaneously
    at the common Poisson epochs $\tau_1,\tau_2,\ldots$. In Model~II,
    the vertex labels remain fixed, while distinct edges are resampled
    asynchronously according to independent Poisson clocks.}
    \label{fig:graph-dynamics}
\end{figure}

\subsection{Model II: independent edge renewal.}

We now introduce the second model. As in Model~I, we start at time
$t=0$ by assigning iid labels
$\smash{(\mathcal{W}_{\vk x})_{\vk x\in\Z^d}}$
to the vertices of the integer lattice $\Z^d$, each with distribution
$\Theta$. Given these labels, we construct the initial graph
$\mathcal{G}(0)$ according to the same connection rule as in Model~I.
Thus, conditionally on the labels, distinct edges are present
independently, and the probability that the edge between $\vk x$ and
$\vk y$ is present is
\[
\mathrm{P}_d\bigl(
    \norm{\vk x-\vk y},
    \mathcal{W}_{\vk x},
    \mathcal{W}_{\vk y}
\bigr).
\]

Unlike in Model~I, neither the labels nor the entire graph are renewed
simultaneously. The labels remain fixed throughout $[0,T]$, while,
conditional on these labels, the edges evolve independently over time.
More precisely, for each pair of distinct vertices
$\vk x,\vk y\in\Z^d$, we associate two non-negative transition rates,
$\smash{\rho_{\vk x,\vk y}}$ and
$\smash{\kappa_{\vk x,\vk y}}$, whose sum is strictly positive.
The rate $\smash{\rho_{\vk x,\vk y}}$ governs the disappearance of an
existing edge: whenever the edge is present, it remains present for an
exponential time with rate $\smash{\rho_{\vk x,\vk y}}$, after which
it disappears. Similarly, the rate
$\smash{\kappa_{\vk x,\vk y}}$ governs the appearance of an absent
edge: whenever the edge is absent, it remains absent for an exponential
time with rate $\smash{\kappa_{\vk x,\vk y}}$, after which it becomes
present.

Consequently, each edge evolves as a continuous-time Markov chain on
$\{0,1\}$, where $1$ represents the presence of the edge and $0$ its
absence. We choose the transition rates so that the stationary
probability of an edge being present agrees with its connection
probability. In particular, we require that, almost surely,
\begin{align*}
    \frac{\kappa_{\vk x,\vk y}}
    {\rho_{\vk x,\vk y}+\kappa_{\vk x,\vk y}}
    =
    \mathrm{P}_d\bigl(
        \norm{\vk x-\vk y},
        \mathcal{W}_{\vk x},
        \mathcal{W}_{\vk y}
    \bigr).
\end{align*}
We further assume that, conditionally on the vertex labels, the edge
processes associated with distinct unordered pairs of vertices are
mutually independent. With this choice of initial distribution and
transition rates, the graph-valued process $\mathcal{G}(\cdot)$ is
stationary.

\begin{remark}
For simplicity, throughout the paper we assume that the total
transition rate is the same for every edge and is normalized to one,
that is,
\[
\rho_{\vk x,\vk y}+\kappa_{\vk x,\vk y}=1.
\]
Under this assumption, the transition rates are determined by the
connection probability function and the vertex labels:
\[
\begin{aligned}
    \rho_{\vk x,\vk y}
    &=
    \rho_{\norm{\vk x-\vk y}}
    (\mathcal{W}_{\vk x},\mathcal{W}_{\vk y}),\qquad
    \kappa_{\vk x,\vk y}
    =
    \kappa_{\norm{\vk x-\vk y}}
    (\mathcal{W}_{\vk x},\mathcal{W}_{\vk y}),
\end{aligned}
\]
where
\begin{align*}
    \rho_r(\omega_1,\omega_2)
    &:=
    1-\mathrm{P}_d(r,\omega_1,\omega_2),\qquad
    \kappa_r(\omega_1,\omega_2)
    :=
    \mathrm{P}_d(r,\omega_1,\omega_2).
\end{align*}
More generally, any common deterministic total transition rate can be
reduced to one by a deterministic rescaling of time. This is not
possible in general when the total transition rates depend on the
edges. Finally, if the connection probability is zero or one, the
corresponding edge is frozen in its stationary state: it is always
absent or always present, respectively.
\end{remark}

For any $\vk x,\vk y\in\Z^d$ and $t\in[0,T]$, we denote by
$\smash{\mathcal{a}_{\vk x,\vk y}(t)}$ the indicator of the presence
of the edge between $\vk x$ and $\vk y$ in $\mathcal{G}(t)$. We next
give a formal construction of these edge indicator processes on a
probability space $(\Omega,\mathcal{F},\mathbb{P})$.

First, let
$\smash{(\mathcal{W}_{\vk x})_{\vk x\in\Z^d}}$
be a collection of iid random variables with distribution $\Theta$.
Independently of these labels, let
\[
\bigl(
\mathcal{U}_{\vk x,\vk y}
\bigr)_{\vk x,\vk y\in\Z^d,\,\vk x\neq\vk y}
\]
be a collection of independent random variables, each uniformly
distributed on $[0,1]$ and indexed by unordered pairs of distinct
vertices. We use the convention
$\smash{\mathcal{U}_{\vk y,\vk x}=\mathcal{U}_{\vk x,\vk y}}$.
These random variables determine the initial graph. More precisely,
for any distinct $\vk x,\vk y\in\Z^d$, define
\begin{align*}
    \mathfrak{K}_{\vk x,\vk y}
    &:=
    \mathfrak{e}_{\vk x,\vk y}
    (\mathcal{W}_{\vk x},\mathcal{W}_{\vk y}),
\end{align*}
where, for $\omega_1,\omega_2\in\mathbb{S}_{\Theta}$,
\begin{align*}
    \mathfrak{e}_{\vk x,\vk y}(\omega_1,\omega_2)
    &:=
    \mathbb{I}\left(
        \mathcal{U}_{\vk x,\vk y}
        <
        \mathrm{P}_d\bigl(
            \norm{\vk x-\vk y},\omega_1,\omega_2
        \bigr)
    \right).
\end{align*}
Thus, conditionally on the vertex labels, the initial edge indicators
are independent Bernoulli random variables with the prescribed
connection probabilities.

We now construct the dynamics of each edge. For any distinct
$\vk x,\vk y\in\Z^d$, labels
$\omega_1,\omega_2\in\mathbb{S}_{\Theta}$, and initial state
$i\in\{0,1\}$, let
\[
\mathfrak{a}^{(\omega_1,\omega_2),(i)}_{\vk x,\vk y}(\cdot)
\]
be a Markov process on $\{0,1\}$, defined for $t\in[0,T]$, with
initial state
\[
\mathfrak{a}^{(\omega_1,\omega_2),(i)}_{\vk x,\vk y}(0)=i
\]
and infinitesimal generator
\begin{align*}
    Q_r(\omega_1,\omega_2)
    &:=
    \begin{pmatrix}
        -\kappa_r(\omega_1,\omega_2)
        & \kappa_r(\omega_1,\omega_2)\\
        \rho_r(\omega_1,\omega_2)
        & -\rho_r(\omega_1,\omega_2)
    \end{pmatrix},
    \qquad r=\norm{\vk x-\vk y}.
\end{align*}
Recall that $\kappa_r(\omega_1,\omega_2)$ and
$\rho_r(\omega_1,\omega_2)$ are the transition rates from state $0$
to state $1$ and from state $1$ to state $0$, respectively.

To construct all these processes simultaneously, for each unordered
pair of distinct vertices $\{\vk x,\vk y\}$ we introduce an independent
rate-one Poisson process $J_{\vk x,\vk y}(\cdot)$, and denote its
successive jump times by
\[
0<\tau_{\vk x,\vk y}^{(1)}
 <\tau_{\vk x,\vk y}^{(2)}
 <\cdots.
\]
We also associate with each unordered pair
$\{\vk x,\vk y\}$ a sequence
$\smash{(U_{\vk x,\vk y}(n))_{n\in\N}}$ of iid uniform random
variables on $[0,1]$. The Poisson processes and uniform random
variables are independent of the vertex labels and of the initial
uniform random variables $\smash{\mathcal{U}_{\vk x,\vk y}}$, and are
mutually independent across distinct unordered pairs.

At each renewal time $\smash{\tau_{\vk x,\vk y}^{(n)}}$, the state of
the edge $\{\vk x,\vk y\}$ is resampled using
$U_{\vk x,\vk y}(n)$. More precisely, for given labels
$\omega_1,\omega_2$, its new state is
\[
\mathbb{I}\left\{
    U_{\vk x,\vk y}(n)
    <
    \mathrm{P}_d\bigl(
        \norm{\vk x-\vk y},\omega_1,\omega_2
    \bigr)
\right\}.
\]
Thus, a renewal need not change the state of the edge: after being
resampled, an edge that is present may remain present, and an edge that
is absent may remain absent. The same Poisson process and uniform marks
are used for all choices of labels and initial states associated with
a given pair of vertices. This construction gives the generator
$\smash{Q_{\norm{\vk x-\vk y}}(\omega_1,\omega_2)}$, since the total
renewal rate is one and, at each renewal epoch, the new state is sampled
from the Bernoulli distribution with success probability
$\smash{\mathrm{P}_d(\norm{\vk x-\vk y},\omega_1,\omega_2)}$.
Moreover, it ensures that the family of processes is jointly measurable
in the labels and independent across distinct unordered pairs of
vertices.

We can now define the edge indicator processes of the graph
$\mathcal{G}(\cdot)$. For any distinct $\vk x,\vk y\in\Z^d$ and
$t\in[0,T]$, set
\begin{align*}
    \mathcal{a}_{\vk x,\vk y}(t)
    &:=
    \mathfrak{a}^{
        (\mathcal{W}_{\vk x},\mathcal{W}_{\vk y}),
        (\mathfrak{K}_{\vk x,\vk y})
    }_{\vk x,\vk y}(t).
\end{align*}
We also set $\mathcal{a}_{\vk x,\vk x}(t):=0$ for every
$\vk x\in\Z^d$. Thus, $\mathcal{a}_{\vk x,\vk y}(t)=1$ if and only
if the edge between $\vk x$ and $\vk y$ is present in
$\mathcal{G}(t)$, and $\mathcal{a}_{\vk x,\vk y}(t)=0$ otherwise.

We finally verify the stationarity of the edge indicator processes.
Fix distinct $\vk x,\vk y\in\Z^d$ and labels
$\omega_1,\omega_2\in\mathbb{S}_{\Theta}$. By the definition of the
transition rates, the stationary probability of state $1$ for the
Markov process
$\smash{\mathfrak{a}^{(\omega_1,\omega_2),(i)}_{\vk x,\vk y}(\cdot)}$
is
\[
\frac{\kappa_{\norm{\vk x-\vk y}}(\omega_1,\omega_2)}
{\rho_{\norm{\vk x-\vk y}}(\omega_1,\omega_2)
+\kappa_{\norm{\vk x-\vk y}}(\omega_1,\omega_2)}
=
\mathrm{P}_d\bigl(
    \norm{\vk x-\vk y},\omega_1,\omega_2
\bigr).
\]
This is precisely the success probability of the Bernoulli random
variable
$\smash{\mathfrak{e}_{\vk x,\vk y}(\omega_1,\omega_2)}$.
Consequently, if the process is initialized at this random variable,
it is stationary. In particular, for every distinct
$\vk x,\vk y\in\Z^d$, the process
$\smash{\mathcal{a}_{\vk x,\vk y}(\cdot)}$ is stationary conditionally
on the vertex labels, and hence is stationary unconditionally as well.

\medskip

We also introduce a separate auxiliary probability space
$(\Omega_{\star},\mathcal{F}_{\star},\mathbb{P}_{\star})$.
On this space, let $\mathcal{W}_{\star}$ be a random variable with
distribution $\Theta$, let $\xi$ be a standard normal random variable,
and let $\chi(\cdot)$ be a stationary centered Gaussian process with
continuous paths. We assume that these three random elements are
mutually independent. The covariance function of $\chi(\cdot)$ is
given, for any $s,t\in[0,T]$, by
\begin{align*}
    \operatorname{Cov}\bigl(\chi(s),\chi(t)\bigr)
    =
    e^{-\abs{t-s}}.
\end{align*}

\section{Main results}\label{sec:mainres}

In this section, we establish laws of large numbers and central
limit theorems for the degree of the origin in the two dynamic
random graph models introduced above. More precisely, we study
the number of vertices within distance $u$ of the origin that
are connected to it, and investigate its asymptotic behaviour
as $u\to\infty$.

The two models exhibit different limiting behaviour, and the difference
can be understood directly from their renewal mechanisms. On the law
of large numbers scale, the randomness generated by the individual
edges averages out, and the limiting degree is determined by the label
of the origin. In Model~I, this label is renewed whenever the entire
graph is renewed, so that the limiting degree is resampled at the successive
global renewal times. In Model~II, the label of the origin remains
fixed, and the limiting degree is therefore constant in time.

The distinction becomes even more pronounced on the central limit
scale. There are two sources of fluctuations: randomness in the labels
of the other vertices, which determines their connection probabilities
to the origin, and randomness in the edge indicators conditional on
these labels. In Model~I, both sources are refreshed simultaneously at
the jump times of the common Poisson clock. The limiting fluctuations
are therefore piecewise constant and are completely renewed at these
jump times. In Model~II, by contrast, the vertex labels remain fixed
while the edges are resampled on independent clocks. The limiting
process consequently contains a time-independent Gaussian component,
arising from the frozen vertex labels, and a time-varying Gaussian
component, arising from the edge dynamics. The latter evolves on the
edge-renewal time scale.

We first introduce some common notation. For $u>0$, let
\begin{align}
    {\tt V}_u :=
    \left\{\vk x\in\Z^d\colon
    0<\norm{\vk x}\leq u\right\}.
    \label{V_u_def}
\end{align}
For Model~I, we denote by
\begin{align*}
    D_u(t)
    :=
    \sum_{\vk x\in{\tt V}_u}a_{\vk 0,\vk x}(t)
\end{align*}
the number of vertices in ${\tt V}_u$ that are adjacent to
the origin at time $t$. Similarly, for Model~II, we write
\begin{align}
    \mathcal D_u(t)
    :=
    \sum_{\vk x\in{\tt V}_u}
    \mathcal a_{\vk 0,\vk x}(t).
    \label{D_cal_def}
\end{align}

The laws of large numbers below establish almost-sure
convergence for each fixed deterministic time $t\in[0,T]$.
The central limit theorems, on the other hand, establish
convergence in distribution of the corresponding processes
in $\D([0,T],\R)$, equipped with the Skorokhod $J_1$ topology.

\subsection{Model I}

We first present the law of large numbers for the degree
process $D_u(\cdot)$.

\begin{theo}\label{main_lln}
Let the pair $(\Theta,\mathrm{P}_d(\cdot,\cdot,\cdot))$
satisfy Assumptions~\textbf{P1} and \textbf{P2}.
Then, for every fixed deterministic $t\in[0,T]$, as
$u\to\infty$,
\begin{align*}
    \frac{D_u(t)}{\nu_d\mathrm{H}(u)}
    \longrightarrow
    {\tt K}_{W_{\vk 0}(J(t))}
    \qquad
    (\Omega,\mathbb P)\text{-almost surely}.
\end{align*}
\end{theo}

Thus, after normalization, the degree is asymptotically determined by
the current label of the origin. Since this label changes only at the
jump times of the common Poisson process, the limiting degree is
piecewise constant in time and is renewed together with the entire
graph.

We next establish a functional central limit theorem for
$D_u(\cdot)$. To state the result, we introduce the
conditional centering process $F_u(\cdot)$ on
$(\Omega,\mathcal F,\mathbb P)$, defined by
\begin{align*}
    F_u(t)
    =
    F_u^\star\bigl(W_{\vk 0}(J(t))\bigr),
    \qquad t\in[0,T],
\end{align*}
where, for $\omega\in\mathbb S_\Theta$,
\begin{align*}
    F_u^\star(\omega)
    =
    \sum_{\vk x\in{\tt V}_u}
    \E{
        \mathrm{P}_d\bigl(
            \norm{\vk x},\omega,W_{\vk 0}(0)
        \bigr)
    }.
\end{align*}

\begin{theo}\label{main_clt}
Let the pair $(\Theta,\mathrm{P}_d(\cdot,\cdot,\cdot))$
satisfy Assumptions~\textbf{P1} and \textbf{P2}.
Then, as $u\to\infty$,
\begin{align*}
    \frac{D_u(\cdot)-F_u(\cdot)}
    {\sqrt{\nu_d\mathrm{H}(u)}}
    \ \xrightarrow{\mathrm d}\
    \xi_{
        {\tt K}_{W_\star(J_\star(\cdot))}
        -
        {\tt M}_{W_\star(J_\star(\cdot))}
    }
    \bigl(J_\star(\cdot)\bigr)
\end{align*}
in $\D([0,T],\R)$.
\end{theo}

The form of the limiting process reflects the global renewal mechanism
of Model~I. Between two successive jump times of $J_\star(\cdot)$,
the limit is constant. At a jump time, the label of the origin is
resampled and the Gaussian fluctuation is renewed at the same time.
Thus, the randomness arising from the vertex labels and that arising
from the edge indicators are refreshed simultaneously and appear
together through the variance
\[
{\tt K}_\omega-{\tt M}_\omega.
\]
The entire limiting fluctuation therefore evolves on the time scale
$1/\mu$ of the global renewal process.

\subsection{Model II}

We now turn to the degree process $\mathcal D_u(\cdot)$
in Model~II. The law of large numbers holds under the same assumptions
as in Model~I. For the functional central limit theorem,
we require an additional assumption on
$(\Theta,\mathrm{P}_d(\cdot,\cdot,\cdot))$.
Recall that $\theta$ denotes a random variable with
distribution $\Theta$.

\begin{enumerate}
    \item[\textbf{P3}]
    For every $\omega\in\mathbb S_\Theta$, there exists
    a finite nonnegative constant ${\tt T}_\omega$
    such that
    \begin{align*}
        \lim_{u\to\infty}
        \frac{1}{\mathrm H(u)}
        \int_0^u r^{d-1}
        \E{
            \bigl(
                \mathrm P_d(r,\omega,\theta)
            \bigr)^2
        }
        \,\mathrm dr
        =
        {\tt T}_\omega.
    \end{align*}
\end{enumerate}

The constants in Assumptions~\textbf{P2} and \textbf{P3} admit a useful
probabilistic interpretation. For a fixed label $\omega$,
the difference ${\tt T}_\omega-{\tt M}_\omega$ measures the
asymptotic contribution of the randomness in the labels of the other
vertices. Indeed, it corresponds to the variance, with respect to the
label of the other endpoint, of the conditional connection
probability. The difference
${\tt K}_\omega-{\tt T}_\omega$, on the other hand, measures the
asymptotic contribution of the Bernoulli edge randomness conditional
on the labels. Hence,
\[
{\tt K}_\omega-{\tt M}_\omega
=
\bigl({\tt T}_\omega-{\tt M}_\omega\bigr)
+
\bigl({\tt K}_\omega-{\tt T}_\omega\bigr).
\]
In Model~I these two contributions are renewed together. In Model~II
they evolve on different time scales: the first is frozen in time,
whereas the second changes as the edges are renewed.

\begin{remark}
Under Assumptions~\textbf{P1}, \textbf{P2}, and \textbf{P3},
the fact that
$\smash{\mathrm P_d(r,\omega,\theta)\in[0,1]}$ for every
$r>0$ and $\omega\in\mathbb S_\Theta$ implies that
\[
    {\tt T}_\omega
    \in
    [{\tt M}_\omega,{\tt K}_\omega],
    \qquad \omega\in\mathbb S_\Theta.
\]
\end{remark}

We can now state the law of large numbers for Model~II.

\begin{theo}\label{main_lln_2}
Let the pair $(\Theta,\mathrm{P}_d(\cdot,\cdot,\cdot))$
satisfy Assumptions~\textbf{P1} and \textbf{P2}. Then, for every fixed deterministic
$t\in[0,T]$, as $u\to\infty$,
\begin{align*}
    \frac{\mathcal D_u(t)}
    {\nu_d\mathrm H(u)}
    \longrightarrow
    {\tt K}_{\mathcal W_{\vk 0}}
    \qquad
    (\Omega,\mathbb P)\text{-almost surely}.
\end{align*}
\end{theo}

Unlike in Model~I, the limiting degree is now constant in time. This
is a direct consequence of the fact that the label
$\mathcal W_{\vk 0}$ of the origin is sampled only once and remains
fixed throughout the evolution. The renewal of the individual edges
is visible only on the smaller, central-limit scale.

We next present a functional central limit theorem for
$\mathcal D_u(\cdot)$. In contrast to Model~I, the
centering term in this case does not depend on time,
since the vertex labels remain fixed throughout the
evolution. We define
\begin{align*}
    \mathcal F_u
    :=
    \mathcal F_u^\star(\mathcal W_{\vk 0}),
\end{align*}
where, for $\omega\in\mathbb S_\Theta$,
\begin{align*}
    \mathcal F_u^\star(\omega)
    :=
    \E{
        \sum_{\vk x\in{\tt V}_u}
        \mathfrak e_{\vk 0,\vk x}
        (\omega,\mathcal W_{\vk x})
    }.
\end{align*}

% To state the central limit theorem, we impose one further
% technical assumption on the pair
% $(\Theta,\mathrm P_d(\cdot,\cdot,\cdot))$.

% \begin{enumerate}
%     \item[\textbf{P5}]
%     For every $\omega\in\mathbb S_\Theta$, there exists
%     a finite positive constant ${\tt C}_\omega$,
%     measurable as a function of $\omega$, such that,
%     for every $u>0$,
%     \begin{align*}
%         \int_0^u r^{d-1}
%         \E{
%             \mathrm P_d(r,\omega,\theta)
%         }
%         \,\mathrm dr
%         \leq
%         {\tt C}_\omega\mathrm H(u),
%     \end{align*}
%     and
%    $ \smash{
%         \E{{\tt C}_\theta^2}<\infty.}$
% \end{enumerate}

We can now formulate the central limit theorem for Model~II.

\begin{theo}\label{main_clt_2}
Let the pair $(\Theta,\mathrm P_d(\cdot,\cdot,\cdot))$
satisfy Assumptions~\textbf{P1}, \textbf{P2}, 
 and \textbf{P3}. Then, as $u\to\infty$,
\begin{align*}
    \frac{\mathcal D_u(\cdot)-\mathcal F_u}
    {\sqrt{\nu_d\mathrm H(u)}}
    \ \xrightarrow{\mathrm d}\
    &\sqrt{
        {\tt T}_{\mathcal W_\star}
        -
        {\tt M}_{\mathcal W_\star}
    }\,\xi
    +
    \sqrt{
        {\tt K}_{\mathcal W_\star}
        -
        {\tt T}_{\mathcal W_\star}
    }\,\chi(\cdot)
\end{align*}
in $\D([0,T],\R)$.
\end{theo}

The two terms in the limiting process have a direct interpretation.
Conditional on $\mathcal W_\star$, the first term,
\[
\sqrt{
    {\tt T}_{\mathcal W_\star}
    -
    {\tt M}_{\mathcal W_\star}
}\,\xi,
\]
is constant over time. It represents the fluctuations generated by
the labels of the other vertices, which are sampled once and then
remain fixed. The second term,
\[
\sqrt{
    {\tt K}_{\mathcal W_\star}
    -
    {\tt T}_{\mathcal W_\star}
}\,\chi(\cdot),
\]
represents the fluctuations generated by the edge indicators
conditional on these labels. Since each edge is resampled at rate one,
this component evolves on a time scale of order one. Conditional on $\mathcal W_\star$, its covariance
between times $s$ and $t$ is proportional to
$e^{-\abs{t-s}}$.

This should be contrasted with Model~I, where the labels and edges are
renewed simultaneously at the jump times of a single Poisson process
with rate $\mu$. There the two sources of fluctuations cannot be
separated by their temporal behaviour: together they give the variance
${\tt K}_\omega-{\tt M}_\omega$, and the entire fluctuation is
renewed on the time scale $1/\mu$. In Model~II, by contrast, the
label-induced component has an infinite time scale, in the sense that
it remains fixed throughout the evolution, whereas the edge-induced
component decorrelates on the time scale of the individual edge
renewals.

The limiting process in Theorem~\ref{main_clt_2} is Gaussian
conditionally on $\mathcal W_\star$. Unconditionally, its distribution
may be a Gaussian mixture.

\section{Examples}\label{sec:examples}

We now illustrate the main results for several concrete connection
functions. Besides verifying the assumptions of the previous section,
the examples highlight three phenomena: robustness with respect to the
precise form of the connection function, situations in which the label
of the origin disappears from the leading-order behaviour, and a change
of scaling caused by the interaction between spatial decay and
heavy-tailed vertex labels.
For the examples involving Pareto-distributed labels, we use the
convention
\[
    \mathbb P(\theta>w)=w^{-\tau},\qquad w\geq 1,
\]
so that $\tau$ is the tail exponent. The proofs of the results below are found in Section \ref{sec:lem_proof}.

\begin{example}[Scale-free percolation]\label{ex_1}\em 
Fix $\lambda,\tau,\alpha>0$. Let $\Theta$ be Pareto distributed with
tail exponent $\tau$, and let
\begin{align*}
    \mathrm{P}_d(r,\omega_1,\omega_2)
    =
    1-\exp\left\{-\frac{\lambda\omega_1\omega_2}{r^\alpha}\right\}.
\end{align*}
Then, at every fixed time, both $G(t)$ and $\mathcal G(t)$ have the
distribution of a scale-free percolation graph. Assumption~\textbf{P1}
is satisfied by construction.

If $\alpha<d$ and $\tau>1$, the assumptions of
Theorems~\ref{main_lln} and~\ref{main_lln_2} are satisfied.
Hence, for Models~I and II, respectively, for every fixed
$t\in[0,T]$, as $u\to\infty$,
$(\Omega,\mathbb P)$-almost surely,
\begin{align*}
    \frac{D_u(t)}{\nu_d u^{d-\alpha}}
    &\longrightarrow
    \frac{\tau\lambda}{(\tau-1)(d-\alpha)}
    W_{\vk 0}\bigl(J(t)\bigr),\\
    \frac{\mathcal D_u(t)}{\nu_d u^{d-\alpha}}
    &\longrightarrow
    \frac{\tau\lambda}{(\tau-1)(d-\alpha)}
    \mathcal W_{\vk 0}.
\end{align*}

For Model~I, Theorem~\ref{main_clt} further yields, as $u\to\infty$
in $\D([0,T],\R)$,
\begin{align*}
    \frac{D_u(\cdot)-F_u(\cdot)}
    {\sqrt{\nu_d u^{d-\alpha}}}
    \xrightarrow{\mathrm d}
    \xi_{
        \frac{\tau\lambda}{(\tau-1)(d-\alpha)}
        W_\star(J_\star(\cdot))
    }
    \bigl(J_\star(\cdot)\bigr).
\end{align*}

For Model~II, under the same conditions $\alpha<d$ and $\tau>1$,
Theorem~\ref{main_clt_2} gives
\begin{align*}
    \frac{\mathcal D_u(\cdot)-\mathcal F_u}
    {\sqrt{\nu_d u^{d-\alpha}}}
    \xrightarrow{\mathrm d}
    \sqrt{
        \frac{\tau\lambda}{(\tau-1)(d-\alpha)}
        \mathcal W_\star
    }\,
    \chi(\cdot).
\end{align*}
Thus, in Model~II only the time-varying edge component remains on the
central-limit scale; the fluctuations caused by the neighbouring
vertex labels are of smaller order.

Suppose now that $0<\tau\leq 1$ and $\alpha\tau<d$. Set
\[
  \mathrm H(u)=
  \begin{cases}
    u^{d-\alpha\tau}, & 0<\tau<1,\\
    u^{d-\alpha}\log(1+u), & \tau=1,
  \end{cases}
  \qquad
  {\tt K}_\omega=
  \begin{cases}
    \dfrac{\Gamma(1-\tau)(\lambda\omega)^\tau}
    {d-\alpha\tau}, & 0<\tau<1,\\[2mm]
    \dfrac{\alpha\lambda\omega}{d-\alpha}, & \tau=1.
  \end{cases}
\]
Assumptions~\textbf{P1}--\textbf{P3} hold with
${\tt M}_\omega=0$ and
${\tt T}_\omega=(2-2^\tau){\tt K}_\omega$.
By Theorems~\ref{main_lln} and~\ref{main_lln_2},
for every fixed $t\in[0,T]$, almost surely as $u\to\infty$,
\[
  \frac{D_u(t)}{\nu_d\mathrm H(u)}
  \longrightarrow {\tt K}_{W_{\vk 0}(J(t))},
  \qquad
  \frac{\mathcal D_u(t)}{\nu_d\mathrm H(u)}
  \longrightarrow {\tt K}_{\mathcal W_{\vk 0}}.
\]
Theorems~\ref{main_clt} and~\ref{main_clt_2} yield,
respectively, as $u\to\infty$ in $\D([0,T],\R)$,
\begin{align*}
  \frac{D_u(\cdot)-F_u(\cdot)}
       {\sqrt{\nu_d\mathrm H(u)}}
  &\xrightarrow{\mathrm d}
  \xi_{{\tt K}_{W_\star(J_\star(\cdot))}}
  \bigl(J_\star(\cdot)\bigr),\\*
  \frac{\mathcal D_u(\cdot)-\mathcal F_u}
       {\sqrt{\nu_d\mathrm H(u)}}
  &\xrightarrow{\mathrm d}
  \sqrt{{\tt K}_{\mathcal W_\star}}\,
  \Bigl(
    \sqrt{2-2^\tau}\,\xi
    +\sqrt{2^\tau-1}\,\chi(\cdot)
  \Bigr).
\end{align*}

For fixed $\alpha<d$, Model~II thus exhibits a transition
at $\tau=1$. Let $X$ denote its limiting fluctuation process.
For $\tau>1$, put
${\tt K}_\omega=\tau\lambda\omega/((\tau-1)(d-\alpha))$.
Then, for $0\leq h\leq T$,
\[
  \operatorname{Cov}
  \bigl(X(0),X(h)\mid\mathcal W_\star\bigr)
  =
  {\tt K}_{\mathcal W_\star}
  \begin{cases}
    2-2^\tau+(2^\tau-1)e^{-h}, & 0<\tau<1,\\
    e^{-h}, & \tau\geq 1.
  \end{cases}
\]
Note that $\mathbb E[{\tt K}_{\mathcal W_\star}]=\infty$
for $0<\tau\leq1$.

For $0<\tau<1$, the frozen neighbouring labels account for
a fraction $2-2^\tau$ of the conditional variance.
At $\tau=1$, this contribution vanishes, while the degree
normalization acquires a logarithmic factor.
\hfill$\spadesuit$
\end{example}

\begin{example}[Spatial truncated-product model]\label{ex_2}\em 
Fix $\lambda,\tau,\alpha>0$. Let $\Theta$ be Pareto distributed with
tail exponent $\tau$, and let
\begin{align*}
    \mathrm{P}_d(r,\omega_1,\omega_2)
    =
    \min\left(
        \frac{\lambda\omega_1\omega_2}{r^\alpha},1
    \right).
\end{align*}
Again, Assumption~\textbf{P1} is satisfied by construction.

If $\alpha<d$ and $\tau>1$, Theorems~\ref{main_lln}
and~\ref{main_lln_2} yield, for Models~I and II, respectively,
for every fixed $t\in[0,T]$, as $u\to\infty$,
$(\Omega,\mathbb P)$-almost surely,
\begin{align*}
    \frac{D_u(t)}{\nu_d u^{d-\alpha}}
    &\longrightarrow
    \frac{\tau\lambda}{(\tau-1)(d-\alpha)}
    W_{\vk 0}\bigl(J(t)\bigr),\\
    \frac{\mathcal D_u(t)}{\nu_d u^{d-\alpha}}
    &\longrightarrow
    \frac{\tau\lambda}{(\tau-1)(d-\alpha)}
    \mathcal W_{\vk 0}.
\end{align*}

For Model~I, Theorem~\ref{main_clt} gives, as $u\to\infty$ in
$\D([0,T],\R)$,
\begin{align*}
    \frac{D_u(\cdot)-F_u(\cdot)}
    {\sqrt{\nu_d u^{d-\alpha}}}
    \xrightarrow{\mathrm d}
    \xi_{
        \frac{\tau\lambda}{(\tau-1)(d-\alpha)}
        W_\star(J_\star(\cdot))
    }
    \bigl(J_\star(\cdot)\bigr).
\end{align*}
For Model~II, under the same conditions $\alpha<d$ and $\tau>1$,
Theorem~\ref{main_clt_2} gives
\begin{align*}
    \frac{\mathcal D_u(\cdot)-\mathcal F_u}
    {\sqrt{\nu_d u^{d-\alpha}}}
    \xrightarrow{\mathrm d}
    \sqrt{
        \frac{\tau\lambda}{(\tau-1)(d-\alpha)}
        \mathcal W_\star
    }\,
    \chi(\cdot).
\end{align*}

For $\tau>1$ and $\alpha<d$, the first two examples thus yield
the same laws of large numbers and, after centering each degree
process by its own conditional mean, the same fluctuation limits.
Indeed, both kernels are asymptotic to
$\lambda\omega_1\omega_2r^{-\alpha}$
as $r\to\infty$ for fixed labels, and $\E{\theta}<\infty$
in this regime.\hfill$\spadesuit$
\end{example}

\begin{example}[A random-radius model]\label{ex_3}\em 
Fix $\beta>0$. Take $(0,1]$ as the label space and let
$\Theta$ be the uniform probability distribution on it. Let
\begin{align*}
    \mathrm{P}_d(r,\omega_1,\omega_2)
    =
    \mathbb I\left(
        \max\left(
            \omega_1^{-1/\beta},
            \omega_2^{-1/\beta}
        \right)
        \geq r
    \right).
\end{align*}

If $\beta<d$, Theorems~\ref{main_lln} and~\ref{main_lln_2} yield,
for Models~I and II, respectively, for every fixed $t\in[0,T]$, as
$u\to\infty$, $(\Omega,\mathbb P)$-almost surely,
\begin{align*}
    \frac{D_u(t)}{\nu_d u^{d-\beta}}
    &\longrightarrow
    \frac{1}{d-\beta},\\
    \frac{\mathcal D_u(t)}{\nu_d u^{d-\beta}}
    &\longrightarrow
    \frac{1}{d-\beta}.
\end{align*}

For Model~I, Theorem~\ref{main_clt} further gives, as $u\to\infty$
in $\D([0,T],\R)$,
\begin{align*}
    \frac{D_u(\cdot)-F_u(\cdot)}
    {\sqrt{\nu_d u^{d-\beta}}}
    \xrightarrow{\mathrm d}
    \xi_{\frac{1}{d-\beta}}
    \bigl(J_\star(\cdot)\bigr).
\end{align*}

Here a vertex with label $\omega$ may be viewed as having radius
$\omega^{-1/\beta}$, with two vertices connected whenever at least one
radius reaches the other. The leading-order degree does not depend on
the label of the origin: for large distances, connections are created
by vertices with sufficiently large random radii.

For Model~II, under the same condition $\beta<d$,
Theorem~\ref{main_clt_2} gives, as $u\to\infty$ in
$\D([0,T],\R)$,
\begin{align*}
    \frac{\mathcal D_u(\cdot)-\mathcal F_u}
    {\sqrt{\nu_d u^{d-\beta}}}
    \xrightarrow{\mathrm d}
    \frac{\xi}{\sqrt{d-\beta}},
\end{align*}
where the limiting process is constant in time. Indeed,
${\tt M}_\omega=0$ and
${\tt T}_\omega={\tt K}_\omega=1/(d-\beta)$.
The connection probability takes only the values zero and one.
Once the vertex labels have been sampled, every edge is therefore
frozen, so that Model~II has no dynamic edge-renewal component
in this example. \hfill$\spadesuit$
\end{example}

\begin{example}[A generalized truncated-product model]\label{ex_4}\em 
Fix $\alpha,\beta,\gamma,\tau>0$. Let $\Theta$ be Pareto distributed
with tail exponent $\tau$, and let
\begin{align*}
    \mathrm{P}_d(r,\omega_1,\omega_2)
    =
    \min\left(
        \frac{
            \bigl(\min(\omega_1,\omega_2)\bigr)^\alpha
            \bigl(\max(\omega_1,\omega_2)\bigr)^\beta
        }{r^\gamma},
        1
    \right).
\end{align*}

Suppose first that $\tau<\beta$ and
$d>\tau\gamma/\beta$. Then Theorems~\ref{main_lln}
and~\ref{main_lln_2} yield, for Models~I and II, respectively,
for every fixed $t\in[0,T]$, as $u\to\infty$,
$(\Omega,\mathbb P)$-almost surely,
\begin{align*}
    \frac{D_u(t)}
    {\nu_d u^{d-\tau\gamma/\beta}}
    &\longrightarrow
    \frac{\beta}
    {(\beta-\tau)(d-\tau\gamma/\beta)}
    W_{\vk 0}^{\alpha\tau/\beta}\bigl(J(t)\bigr),\\
    \frac{\mathcal D_u(t)}
    {\nu_d u^{d-\tau\gamma/\beta}}
    &\longrightarrow
    \frac{\beta}
    {(\beta-\tau)(d-\tau\gamma/\beta)}
    \mathcal W_{\vk 0}^{\alpha\tau/\beta}.
\end{align*}
For Model~I, Theorem~\ref{main_clt} also gives, as $u\to\infty$
in $\D([0,T],\R)$,
\begin{align*}
    \frac{D_u(\cdot)-F_u(\cdot)}
    {\sqrt{\nu_d u^{d-\tau\gamma/\beta}}}
    \xrightarrow{\mathrm d}
    \xi_{
        \frac{\beta}
        {(\beta-\tau)(d-\tau\gamma/\beta)}
        W_\star^{\alpha\tau/\beta}(J_\star(\cdot))
    }
    \bigl(J_\star(\cdot)\bigr).
\end{align*}
For Model~II in the same regime $\tau<\beta$ and
$d>\tau\gamma/\beta$, put
\[
    \delta:=d-\frac{\tau\gamma}{\beta}>0.
\]
Theorem~\ref{main_clt_2} yields, as $u\to\infty$ in
$\D([0,T],\R)$,
\begin{align*}
    \frac{\mathcal D_u(\cdot)-\mathcal F_u}
    {\sqrt{\nu_d u^\delta}} \xrightarrow{\mathrm d}
    \mathcal W_\star^{\alpha\tau/(2\beta)}
    \left(
        \sqrt{\frac{2\beta}{(2\beta-\tau)\delta}}\,\xi
        +
        \sqrt{
            \frac{\beta\tau}
            {(\beta-\tau)(2\beta-\tau)\delta}
        }\,\chi(\cdot)
    \right).
\end{align*}
Thus both the time-independent contribution from the neighbouring
vertex labels and the dynamic contribution from edge renewal
remain on the central-limit scale.

Suppose next that $\tau>\beta$, $d>\gamma$, and
$\alpha\neq\tau$. Theorems~\ref{main_lln} and~\ref{main_lln_2}
then yield
\begin{align*}
    \frac{D_u(t)}{\nu_d u^{d-\gamma}}
    &\longrightarrow
    \frac{\tau(\beta-\alpha)
    W_{\vk 0}^{\alpha+\beta-\tau}(J(t))}
    {(\beta-\tau)(\alpha-\tau)(d-\gamma)}
    -
    \frac{\tau W_{\vk 0}^{\beta}(J(t))}
    {(\alpha-\tau)(d-\gamma)},\\
    \frac{\mathcal D_u(t)}{\nu_d u^{d-\gamma}}
    &\longrightarrow
    \frac{\tau(\beta-\alpha)
    \mathcal W_{\vk 0}^{\alpha+\beta-\tau}}
    {(\beta-\tau)(\alpha-\tau)(d-\gamma)}
    -
    \frac{\tau\mathcal W_{\vk 0}^{\beta}}
    {(\alpha-\tau)(d-\gamma)},
\end{align*}
almost surely for every fixed $t\in[0,T]$. For Model~I,
Theorem~\ref{main_clt} further yields
\begin{align*}
    \frac{D_u(\cdot)-F_u(\cdot)}
    {\sqrt{\nu_d u^{d-\gamma}}}
    \xrightarrow{\mathrm d}
    \xi_{
        \frac{\tau(\beta-\alpha)
        W_\star^{\alpha+\beta-\tau}(J_\star(\cdot))}
        {(\beta-\tau)(\alpha-\tau)(d-\gamma)}
        -
        \frac{\tau W_\star^\beta(J_\star(\cdot))}
        {(\alpha-\tau)(d-\gamma)}
    }
    \bigl(J_\star(\cdot)\bigr).
\end{align*}

If $\tau>\beta$, $d>\gamma$, and $\alpha=\tau$, the same two
laws of large numbers become
\begin{align*}
    \frac{D_u(t)}{\nu_d u^{d-\gamma}}
    &\longrightarrow
    \frac{\tau W_{\vk 0}^{\beta}(J(t))}{d-\gamma}
    \left(
        \ln\bigl(W_{\vk 0}(J(t))\bigr)
        +\frac{1}{\tau-\beta}
    \right),\\
    \frac{\mathcal D_u(t)}{\nu_d u^{d-\gamma}}
    &\longrightarrow
    \frac{\tau\mathcal W_{\vk 0}^{\beta}}{d-\gamma}
    \left(
        \ln(\mathcal W_{\vk 0})
        +\frac{1}{\tau-\beta}
    \right),
\end{align*}
and Theorem~\ref{main_clt} gives for Model~I
\begin{align*}
    \frac{D_u(\cdot)-F_u(\cdot)}
    {\sqrt{\nu_d u^{d-\gamma}}}
    \xrightarrow{\mathrm d}
    \xi_{
        \frac{\tau W_\star^\beta(J_\star(\cdot))}
        {d-\gamma}
        \left(
            \ln\bigl(W_\star(J_\star(\cdot))\bigr)
            +\frac{1}{\tau-\beta}
        \right)
    }
    \bigl(J_\star(\cdot)\bigr).
\end{align*}

For Model~II in the regime $\tau>\beta$ and $d>\gamma$,
the assumptions of Theorem~\ref{main_clt_2} are satisfied.
If $\alpha\neq\tau$, this theorem yields
\begin{align*}
    \frac{\mathcal D_u(\cdot)-\mathcal F_u}
    {\sqrt{\nu_d u^{d-\gamma}}}
    \xrightarrow{\mathrm d}
    \sqrt{
        \frac{\tau(\beta-\alpha)
        \mathcal W_\star^{\alpha+\beta-\tau}}
        {(\beta-\tau)(\alpha-\tau)(d-\gamma)}
        -
        \frac{\tau\mathcal W_\star^\beta}
        {(\alpha-\tau)(d-\gamma)}
    }\,
    \chi(\cdot),
\end{align*}
whereas, if $\alpha=\tau$,
\begin{align*}
    \frac{\mathcal D_u(\cdot)-\mathcal F_u}
    {\sqrt{\nu_d u^{d-\gamma}}}
    \xrightarrow{\mathrm d}
    \sqrt{
        \frac{\tau\mathcal W_\star^\beta}{d-\gamma}
        \left(
            \ln(\mathcal W_\star)
            +\frac{1}{\tau-\beta}
        \right)
    }\,
    \chi(\cdot).
\end{align*}

This example exhibits a change of regime. When $\tau<\beta$,
the heavy tail of the vertex labels changes the effective spatial
decay, leading to the normalization
$u^{d-\tau\gamma/\beta}$. When $\tau>\beta$, the relevant moment of
the labels is finite and the spatial decay $r^{-\gamma}$ determines
the normalization $u^{d-\gamma}$. The case $\alpha=\tau$ is a further
borderline case, reflected in the logarithmic dependence on the label
of the origin. For Model~II, the fluctuations caused by neighbouring
vertex labels and those caused by edge renewal both contribute when
$\tau<\beta$. When $\tau>\beta$, only the edge-renewal component
remains. \hfill$\spadesuit$
\end{example}

\section{Proof of main results}\label{sec:proof_main}

\subsection{Model I}

The proof is based on fixing the current renewal epoch and the label
of the origin. Once these are fixed, the indicators of the edges
incident to the origin are independent Bernoulli random variables.
We first derive the asymptotic mean and variance of their sum. The
mean asymptotics yield the law of large numbers, while the variance
asymptotics give the finite-dimensional limits needed for the central
limit theorem. The remaining step is to establish tightness of the
degree process.

For $\omega\in\mathbb{S}_{\Theta}$ and $n\in\N_0$, define
\begin{align*}
    D^{(\omega)}_{u}(n)
    &:=
    \sum_{\vk x\in{\tt V}_u}
    \mathbb{I}\left(
        U_{\vk 0,\vk x}(n)
        <
        \mathrm{P}_d\bigl(
            \norm{\vk x},\omega,W_{\vk x}(n)
        \bigr)
    \right)
    :=
    \sum_{\vk x\in{\tt V}_u}\eta_{n,\omega}(\vk x).
\end{align*}
Then, for every $u>0$ and $t\in[0,T]$,
\begin{align*}
    D_u(t)
    =
    D^{(W_{\vk 0}(J(t)))}_u\bigl(J(t)\bigr)
\end{align*}
$(\Omega,\mathbb{P})$-almost surely. Thus,
$\smash{D^{(\omega)}_u(n)}$ is the degree obtained at renewal epoch
$n$ when the label of the origin is fixed at $\omega$.

We first assess its asymptotic mean and variance.

\begin{lem}\label{D_omega}
For every $\omega\in\mathbb{S}_{\Theta}$ and $n\in\N_0$, under
Assumptions~\textbf{P1} and~\textbf{P2}, as $u\to\infty$,
\begin{align}
    \frac{\E{D^{(\omega)}_u(n)}}
    {\nu_d\mathrm{H}(u)}
    &\longrightarrow
    {\tt K}_\omega.
    \label{cond_exp}
\end{align}
Moreover,
\begin{align}
    \frac{\Var{D^{(\omega)}_u(n)}}
    {\nu_d\mathrm{H}(u)}
    &\longrightarrow
    {\tt K}_\omega-{\tt M}_\omega.
    \label{cond_var}
\end{align}
\end{lem}

\noindent The proof of Lemma~\ref{D_omega} is postponed to
Section~\ref{sec:lem_proof}.

For fixed $\omega\in\mathbb{S}_{\Theta}$ and $n\in\N_0$,
$\smash{D^{(\omega)}_u(n)}$ is a sum of independent Bernoulli random
variables. The variance asymptotics in Lemma~\ref{D_omega}, together
with boundedness of the summands, therefore give the following
central limit theorem.

\begin{lem}\label{normal_limit}
Under Assumptions~\textbf{P1} and \textbf{P2}, for every
$n\in\N_0$ and $\omega\in\mathbb{S}_{\Theta}$, as $u\to\infty$,
\begin{align*}
    \frac{
        D^{(\omega)}_u(n)
        -
        \E{D^{(\omega)}_u(n)}
    }
    {\sqrt{\nu_d\mathrm{H}(u)}}
    \xrightarrow{\mathrm d}
    \xi_{{\tt K}_\omega-{\tt M}_\omega}(n).
\end{align*}
\end{lem}

\noindent  The proof of Lemma~\ref{normal_limit} is postponed to
Section~\ref{sec:lem_proof}.
For $u>0$ and $t\in[0,T]$, define
\begin{align*}
    \widetilde\xi_u(t)
    :=
    \frac{D_u(t)-F_u(t)}
    {\sqrt{\nu_d\mathrm{H}(u)}}.
\end{align*}
Applying Lemma~\ref{normal_limit} at the successive renewal epochs
gives the following finite-dimensional convergence.

\begin{lem}\label{FDD_gauss}
Under Assumptions~\textbf{P1} and \textbf{P2}, as $u\to\infty$,
\begin{align*}
    \widetilde\xi_u(\cdot)
    \xrightarrow{\mathrm{fdd}}
    \xi_{
        {\tt K}_{W_{\star}(J_{\star}(\cdot))}
        -
        {\tt M}_{W_{\star}(J_{\star}(\cdot))}
    }
    \bigl(J_{\star}(\cdot)\bigr).
\end{align*}
\end{lem}

\noindent  The proof of Lemma~\ref{FDD_gauss} is postponed to
Section~\ref{sec:lem_proof}.
We also need the asymptotic behaviour of the centering term. Define
\begin{align*}
    \overline\xi_u(t)
    :=
    \frac{F_u(t)}
    {\nu_d\mathrm{H}(u)}.
\end{align*}
The mean asymptotics in Lemma~\ref{D_omega} immediately give the
following result.

\begin{lem}\label{cond_exp_convergence}
Under Assumptions~\textbf{P1} and~\textbf{P2}, for every fixed
$t\in[0,T]$, as $u\to\infty$,
\begin{align*}
    \overline\xi_u(t)
    \longrightarrow
    {\tt K}_{W_{\vk 0}(J(t))}
\end{align*}
$(\Omega,\mathbb{P})$-almost surely.
\end{lem}

\medskip

\noindent\prooftheo{main_lln}
We use the decomposition
\begin{align*}
    \frac{D_u(t)}{\nu_d\mathrm{H}(u)}
    &=
    \frac{D_u(t)-F_u(t)}
    {\nu_d\mathrm{H}(u)}
    +
    \frac{F_u(t)}
    {\nu_d\mathrm{H}(u)}.
\end{align*}
By Lemma~\ref{cond_exp_convergence}, the second term converges
$(\Omega,\mathbb{P})$-almost surely to
$\smash{{\tt K}_{W_{\vk 0}(J(t))}}$. We show that the first term
converges almost surely to zero.

Fix $n\in\N_0$ and $\omega\in\mathbb{S}_{\Theta}$. Enumerate
$\mathbb{Z}^d\setminus\{\vk 0\}$ as
$\smash{(\vk i_k)_{k\geqslant 1}}$ in non-decreasing order of norm,
and set
\[
X_k:=\eta_{n,\omega}(\vk i_k),\qquad
p_k:=\E{X_k},\qquad
m_N:=\sum_{k=1}^N p_k.
\]
If $m_N\to\infty$, then
\begin{align*}
    \sum_{k=1}^{\infty}
    \frac{\Var{X_k}}{(1+m_k)^2}
    &\leqslant
    \sum_{k=1}^{\infty}
    \frac{p_k}{(1+m_k)^2}\leqslant
    \int_0^\infty\frac{\td x}{(1+x)^2}
    <\infty.
\end{align*}
Kolmogorov's convergence theorem and Kronecker's lemma therefore imply
\begin{align*}
    \frac{\sum_{k=1}^N(X_k-p_k)}
    {1+m_N}
    \longrightarrow0
\end{align*}
almost surely.

For $u>0$, let $N(u):=\abs{{\tt V}_u}$. Since
$\smash{\E{D_u^{(\omega)}(n)}=m_{N(u)}}$, it follows from
\eqref{cond_exp} that
\begin{align*}
    \frac{
        D_u^{(\omega)}(n)
        -
        \E{D_u^{(\omega)}(n)}
    }
    {\nu_d\mathrm{H}(u)}
    &=
    \frac{
        \sum_{k=1}^{N(u)}(X_k-p_k)
    }
    {1+m_{N(u)}}
    \frac{
        1+m_{N(u)}
    }
    {\nu_d\mathrm{H}(u)}
    \longrightarrow0
\end{align*}
almost surely.

If $m_N$ has a finite limit, then
$\sum_{k\geqslant 1}p_k<\infty$, and hence, by the
Borel--Cantelli lemma, $\sum_{k\geqslant 1}X_k<\infty$ almost surely.
Since $\mathrm{H}(u)\to\infty$, the same conclusion follows.

The preceding argument holds for every $n\in\N_0$ and
$\Theta$-almost every $\omega$. Integrating with respect to the label
of the origin and taking a countable intersection over $n$ gives
\begin{align*}
    \frac{
        D_u^{(W_{\vk 0}(n))}(n)
        -
        \E{
            D_u^{(W_{\vk 0}(n))}(n)
            \mid W_{\vk 0}(n)
        }
    }
    {\nu_d\mathrm{H}(u)}
    \longrightarrow0
\end{align*}
almost surely for every $n\in\N_0$. Substituting $n=J(t)$ therefore
gives
\[
    \frac{D_u(t)-F_u(t)}
    {\nu_d\mathrm{H}(u)}
    \longrightarrow0
\]
almost surely. Together with Lemma~\ref{cond_exp_convergence}, this
proves the theorem.
\QED

\medskip

To establish Theorem~\ref{main_clt}, it remains to prove tightness.

\begin{lem}\label{tightness_lem}
For every $0\leqslant r\leqslant s\leqslant t\leqslant T$,
$u>0$, and $l>0$,
\begin{align*}
    \pk{
        \min\left(
            \abs{\widetilde\xi_u(s)-\widetilde\xi_u(r)},
            \abs{\widetilde\xi_u(t)-\widetilde\xi_u(s)}
        \right)
        \geqslant l
    }
    \leqslant
    \mu^2(t-r)^2.
\end{align*}
\end{lem}

\noindent  The proof of Lemma~\ref{tightness_lem} is postponed to
Section~\ref{sec:lem_proof}.

\medskip

\noindent\prooftheo{main_clt}
We apply \cite[Theorem~13.5]{billingsley2013convergence}.
Lemma~\ref{FDD_gauss} gives convergence of the finite-dimensional
distributions, while Lemma~\ref{tightness_lem} gives
\cite[(13.13)]{billingsley2013convergence}. The limiting process is
almost surely continuous at the deterministic endpoint $T$, since
$J_{\star}$ has no jump at $T$ almost surely. Hence,
\cite[Theorem~13.5]{billingsley2013convergence}, with
$\beta=0$, $\alpha=1$, and $F(t)=\mu t$, yields the claimed
convergence in $\D([0,T],\R)$.
\QED

\subsection{Model II}

For Model~II, the label of the origin remains fixed throughout time.
We therefore fix this label and consider the resulting degree process.
The edge processes incident to the origin are then independent across
neighbouring vertices, although each individual edge remains correlated
over time. We first determine the asymptotic mean and covariance of
the degree process. The covariance decomposition will also explain the
two Gaussian components appearing in Theorem~\ref{main_clt_2}.

For $\omega\in\mathbb{S}_{\Theta}$, $\vk x\neq\vk 0$, and
$t\in[0,T]$, define
\begin{align}
    \mathcal{a}_{\vk 0,\vk x}^{(\omega)}(t)
    &:=
    \mathfrak{a}^{
        (\omega,\mathcal{W}_{\vk x}),
        \left(
            \mathfrak{e}_{\vk 0,\vk x}
            (\omega,\mathcal{W}_{\vk x})
        \right)
    }_{\vk 0,\vk x}(t),
    \label{a_quenched_2}\\
    \mathcal{D}^{(\omega)}_u(t)
    &:=
    \sum_{\vk x\in{\tt V}_u}
    \mathcal{a}^{(\omega)}_{\vk 0,\vk x}(t).
    \label{D_quenched_2}
\end{align}
These processes realize the conditional law of the incident edges and
the degree process when the label of the origin is fixed at $\omega$.
For fixed $\omega$, the processes
$\smash{\mathcal{a}^{(\omega)}_{\vk 0,\vk x}(\cdot)}$ are independent
across $\vk x\in\mathbb{Z}^d\setminus\{\vk 0\}$.

Since each edge process is stationary,
$\smash{\mathcal{D}^{(\omega)}_u(\cdot)}$ is stationary as well.
Its asymptotic mean and covariance are given by the following lemma.

\begin{lem}\label{D_omega_2}
For every $\omega\in\mathbb{S}_{\Theta}$ and $t\in[0,T]$, under
Assumptions~\textbf{P1} and~\textbf{P2}, as $u\to\infty$,
\begin{align}
    \frac{
        \E{\mathcal{D}^{(\omega)}_u(t)}
    }
    {\nu_d\mathrm{H}(u)}
    &\longrightarrow
    {\tt K}_\omega.
    \label{cond_exp_2}
\end{align}
If, in addition, Assumption~\textbf{P3} holds, then,
for every $s,t\in[0,T]$,
\begin{align}
    \frac{
        \operatorname{Cov}\left(
            \mathcal{D}^{(\omega)}_u(s),
            \mathcal{D}^{(\omega)}_u(t)
        \right)
    }
    {\nu_d\mathrm{H}(u)}
    &\longrightarrow
    {\tt T}_\omega-{\tt M}_\omega
    +
    \bigl({\tt K}_\omega-{\tt T}_\omega\bigr)
    e^{-\abs{t-s}}.
    \label{cond_var_2}
\end{align}
\end{lem}

\noindent  The proof of Lemma~\ref{D_omega_2} is postponed to
Section~\ref{sec:lem_proof}.
It is noted that the two terms in \eqref{cond_var_2} have different origins. The
constant term ${\tt T}_\omega-{\tt M}_\omega$ is generated by the
vertex labels, which remain fixed over time. The second term,
$\smash{({\tt K}_\omega-{\tt T}_\omega)e^{-\abs{t-s}}}$, is generated
by the edge indicators and decays on the edge-renewal time scale.
This is precisely the decomposition appearing in the limiting process
of Theorem~\ref{main_clt_2}.

The mean asymptotics immediately give the corresponding result for
the centering term.

\begin{lem}\label{cond_exp_convergence_2}
Under Assumptions~\textbf{P1} and~\textbf{P2}, as $u\to\infty$,
\begin{align*}
    \frac{
        \mathcal{F}_u^\star(\mathcal{W}_{\vk 0})
    }
    {\nu_d\mathrm{H}(u)}
    \longrightarrow
    {\tt K}_{\mathcal{W}_{\vk 0}}
\end{align*}
$(\Omega,\mathbb{P})$-almost surely.
\end{lem}

We next establish the finite-dimensional limit for a fixed label of
the origin.

\begin{lem}\label{normal_limit_2}
Under Assumptions~\textbf{P1}--\textbf{P3}, for every
$\omega\in\mathbb{S}_{\Theta}$, as $u\to\infty$,
\begin{align*}
    \frac{
        \mathcal{D}^{(\omega)}_u(\cdot)
        -
        \E{\mathcal{D}^{(\omega)}_u(\cdot)}
    }
    {\sqrt{\nu_d\mathrm{H}(u)}}
    \xrightarrow{\mathrm{fdd}}
    \sqrt{{\tt T}_\omega-{\tt M}_\omega}\,\xi
    +
    \sqrt{{\tt K}_\omega-{\tt T}_\omega}\,\chi(\cdot).
\end{align*}
\end{lem}

\noindent  The proof of Lemma~\ref{normal_limit_2} is postponed to
Section~\ref{sec:lem_proof}.

\medskip

\noindent\prooftheo{main_lln_2}
We use the decomposition
\begin{align*}
    \frac{\mathcal{D}_u(t)}
    {\nu_d\mathrm{H}(u)}
    &=
    \frac{
        \mathcal{D}_u(t)
        -
        \mathcal{F}_u^\star(\mathcal{W}_{\vk 0})
    }
    {\nu_d\mathrm{H}(u)}
    +
    \frac{
        \mathcal{F}_u^\star(\mathcal{W}_{\vk 0})
    }
    {\nu_d\mathrm{H}(u)}.
\end{align*}
By Lemma~\ref{cond_exp_convergence_2}, the second term converges
$(\Omega,\mathbb{P})$-almost surely to
$\smash{{\tt K}_{\mathcal{W}_{\vk 0}}}$.

For each fixed $t$, the variables
$\smash{\mathcal{a}^{(\omega)}_{\vk 0,\vk x}(t)}$, with
$\vk x\in\mathbb{Z}^d\setminus\{\vk 0\}$, are independent Bernoulli
random variables. The same strong-law argument as in the proof of
Theorem~\ref{main_lln}, using \eqref{cond_exp_2}, therefore gives
\begin{align*}
    \frac{
        \mathcal{D}^{(\omega)}_u(t)
        -
        \E{\mathcal{D}^{(\omega)}_u(t)}
    }
    {\nu_d\mathrm{H}(u)}
    \longrightarrow0
\end{align*}
almost surely for $\Theta$-almost every $\omega$. Integrating with
respect to the label of the origin gives
\[
    \frac{
        \mathcal{D}_u(t)
        -
        \mathcal{F}_u^\star(\mathcal{W}_{\vk 0})
    }
    {\nu_d\mathrm{H}(u)}
    \longrightarrow0
\]
$(\Omega,\mathbb{P})$-almost surely. This proves the theorem.
\QED

\medskip

To establish Theorem~\ref{main_clt_2}, it remains to prove tightness.
For this purpose we use the following moment bound.

\begin{lem}\label{tightness_2}
Under Assumptions~\textbf{P1} and~\textbf{P2}, for
$\Theta$-almost every $\omega\in\mathbb S_\Theta$, there exists
$u_\omega<\infty$ such that, for every $u\ge u_\omega$ and
$0\le r<s<t\le T$,
\begin{align*}
    &\E{
        \bigl(
            \mathcal D_u^{(\omega)}(s)
            -\mathcal D_u^{(\omega)}(r)
        \bigr)^2
        \bigl(
            \mathcal D_u^{(\omega)}(t)
            -\mathcal D_u^{(\omega)}(s)
        \bigr)^2
    }\\
    &\qquad\le
    7(1+{\tt K}_\omega)^2
    \bigl(\nu_d\mathrm H(u)\bigr)^2
    (s-r)(t-s).
\end{align*}
\end{lem}

\noindent  The proof of Lemma~\ref{tightness_2} is postponed to
Section~\ref{sec:lem_proof}.

\medskip

\noindent\prooftheo{main_clt_2}
We again apply \cite[Theorem~13.5]{billingsley2013convergence}.
Lemma~\ref{normal_limit_2} gives the finite-dimensional limit for
every fixed value of the label of the origin. Thus, for
$\Theta$-almost every $\omega\in\mathbb S_\Theta$,
\begin{align*}
    \frac{
        \mathcal{D}^{(\omega)}_u(\cdot)
        -\mathcal{F}_u^\star(\omega)
    }
    {\sqrt{\nu_d\mathrm{H}(u)}}
    \xrightarrow{\mathrm{fdd}}
    \sqrt{{\tt T}_\omega-{\tt M}_\omega}\,\xi
    +
    \sqrt{{\tt K}_\omega-{\tt T}_\omega}\,\chi(\cdot).
\end{align*}

It remains to verify tightness for this fixed $\omega$. Since
$\smash{\mathcal{D}^{(\omega)}_u(\cdot)}$ is stationary,
\begin{align*}
    \E{\mathcal{D}^{(\omega)}_u(t)}
    =
    \mathcal{F}_u^\star(\omega),
    \qquad t\in[0,T].
\end{align*}
Moreover, the centering term $\mathcal{F}_u^\star(\omega)$ is
independent of time and therefore cancels from all increments.
Hence, for $0\leqslant r<s<t\leqslant T$ and all sufficiently
large $u$, depending on $\omega$, Lemma~\ref{tightness_2} gives
\begin{align*}
    &\E{
        \left(
            \frac{
                \mathcal{D}^{(\omega)}_u(s)
                -\mathcal{D}^{(\omega)}_u(r)
            }
            {\sqrt{\nu_d\mathrm{H}(u)}}
        \right)^2
        \left(
            \frac{
                \mathcal{D}^{(\omega)}_u(t)
                -\mathcal{D}^{(\omega)}_u(s)
            }
            {\sqrt{\nu_d\mathrm{H}(u)}}
        \right)^2
    }\\
    &\qquad\leqslant
    7(1+{\tt K}_\omega)^2(t-r)^2.
\end{align*}
The constant on the right-hand side is finite for this fixed
$\omega$. As a consequence,\\
$\smash{(\mathcal{D}^{(\omega)}_u(\cdot)
-\mathcal{F}_u^\star(\omega))/\sqrt{\nu_d\mathrm{H}(u)}}$
satisfies \cite[(13.14)]{billingsley2013convergence} for all
sufficiently large $u$. Since the limiting process has continuous
sample paths, \cite[Theorem~13.5]{billingsley2013convergence}, with
$\beta=1$, $\alpha=1$, and
\begin{align*}
    F_\omega(t):=\sqrt7(1+{\tt K}_\omega)t,
\end{align*}
upgrades the above finite-dimensional convergence to weak
convergence in $\D([0,T],\R)$ for this fixed $\omega$.

Finally, let $\Phi$ be a bounded continuous real-valued function on
$\D([0,T],\R)$ equipped with the Skorokhod topology. The conditional
weak convergence proved above implies convergence of the
corresponding expectations for $\Theta$-almost every $\omega$.
These expectations are bounded in absolute value by
$\|\Phi\|_\infty$. Integrating with respect to $\Theta$ and applying
dominated convergence therefore yields the claimed unconditional
weak convergence.
\QED

\section{Proofs of auxiliary lemmas}\label{sec:lem_proof}

We first establish a preliminary result that allows sums over lattice
points to be replaced asymptotically by radial integrals. We then prove
the auxiliary results for Model~I, followed by those for Model~II.
The main ingredients are standard limit theorems for sums of independent
random variables, together with explicit calculations of the mean and
covariance structure of the degree processes. We conclude the section
by verifying the assumptions of the main results for the examples
considered in Section~\ref{sec:examples}.

\subsection{A lattice-sum approximation}

The following lemma will be used repeatedly to replace sums over
lattice points by radial integrals. The monotonicity of the summand
allows us to compare each lattice contribution with the integral over
an adjacent unit cube.

\begin{lem}\label{lem:sum_to_int}
Let $f:(0,\infty)\to[0,1]$ be non-negative and non-increasing. If
\begin{align*}
    \int_0^\infty r^{d-1}f(r)\td r=\infty,
\end{align*}
then, as $u\to\infty$,
\begin{align}
    \sum_{\vk x\in{\tt V}_u}f(\norm{\vk x})
    \sim
    \nu_d\int_0^u r^{d-1}f(r)\td r.
    \label{S_sim_I}
\end{align}
\end{lem}

\medskip

\noindent\prooflem{lem:sum_to_int}
For $k\in\sprod{d}=\{1,\ldots,d\}$ and $u>0$, define
\begin{align}
    S_k(u)
    &:=
    \sum_{\vk x\in{\tt V}^{(k)}_u}f(\norm{\vk x}),
    \label{S_k_def}\\
    I_k(u)
    &:=
    \int_{\substack{\vk x\in\R^k\\ \norm{\vk x}<u}}
    f(\norm{\vk x})\td\vk x
    =
    \nu_k\int_0^u r^{k-1}f(r)\td r,
    \label{I_k_def}
\end{align}
where $\nu_k$ is the surface area of the unit sphere in $\R^k$ and
${\tt V}^{(k)}_u:=\{\vk x\in\Z^k:0<\norm{\vk x}\leqslant u\}$.

We first show that the lower-dimensional integrals are negligible
relative to $I_d(u)$. Fix $1\leqslant k<d$ and
$\varepsilon\in(0,1)$. For $u>1/\varepsilon$,
\begin{align*}
    I_k(u)
    &=
    \nu_k\int_0^{1/\varepsilon}r^{k-1}f(r)\td r
    +
    \nu_k\int_{1/\varepsilon}^u r^{k-1}f(r)\td r\\
    &\leqslant
    \nu_k\int_0^{1/\varepsilon}r^{k-1}f(r)\td r
    +
    \frac{\nu_k}{\nu_d}\varepsilon^{d-k}
    \nu_d\int_{1/\varepsilon}^u r^{d-1}f(r)\td r\\
    &\leqslant
    \nu_k\int_0^{1/\varepsilon}r^{k-1}f(r)\td r
    +
    \frac{\nu_k}{\nu_d}\varepsilon^{d-k}I_d(u).
\end{align*}
Since $I_d(u)\to\infty$, for all sufficiently large $u$,
\begin{align}
    I_k(u)
    \leqslant
    \left(
        \varepsilon
        +
        \frac{\nu_k}{\nu_d}\varepsilon^{d-k}
    \right)
    I_d(u).
    \label{I_small_k}
\end{align}
Since $\varepsilon>0$ is arbitrary, this shows in particular that
$I_k(u)=o(I_d(u))$ for every $k<d$.

We next compare the lattice sums with these integrals. For
$k\in\sprod{d}$, $u>0$, and $l\in\{0,\ldots,k-1\}$, let
\begin{align*}
    {\tt V}^{(k)}_{u,l}
    :=
    \left\{
        \vk x\in{\tt V}^{(k)}_u:
        \abs{\{i\in\sprod{k}:x_i=0\}}=l
    \right\}.
\end{align*}
Thus, ${\tt V}^{(k)}_{u,l}$ consists of the lattice points with
exactly $l$ zero coordinates. Then
\begin{align}
    S_k(u)
    &=
    \sum_{l=0}^{k-1}
    \sum_{\vk x\in{\tt V}^{(k)}_{u,l}}
    f(\norm{\vk x}),
    \notag\\
    \sum_{\vk x\in{\tt V}^{(k)}_{u,l}}
    f(\norm{\vk x})
    &=
    \binom{k}{l}S^\star_{k-l}(u),
    \label{f_to_s}
\end{align}
where
$\smash{S^\star_l(u):=
\sum_{\vk x\in{\tt V}^{(l)}_{u,0}}f(\norm{\vk x})}$.

For $\vk x\in{\tt V}^{(k)}_u$, define the inward and outward unit
cubes
\begin{align*}
    [\vk x]^{(k)}_{-}
    &:=
    \left\{
        \vk y\in\R^k:
        y_i\in
        \left[
            \min\bigl(x_i,x_i-\operatorname{sign}(x_i)\bigr),
            \max\bigl(x_i,x_i-\operatorname{sign}(x_i)\bigr)
        \right],
        \ i\in\sprod{k}
    \right\},\\
    [\vk x]^{(k)}_{+}
    &:=
    \left\{
        \vk y\in\R^k:
        y_i\in
        \left[
            \min\bigl(x_i,x_i+\operatorname{sign}(x_i)\bigr),
            \max\bigl(x_i,x_i+\operatorname{sign}(x_i)\bigr)
        \right],
        \ i\in\sprod{k}
    \right\}.
\end{align*}
Here $\operatorname{sign}(c)$ has its usual meaning when $c\neq0$.
If $c=0$, either sign may be chosen; below, all possible choices are
taken when needed.

Since $f$ is non-increasing, for every
$\vk x\in{\tt V}^{(k)}_u$,
\begin{align}
    f(\norm{\vk x})
    &\geqslant
    \int_{\vk y\in[\vk x]^{(k)}_{+}}
    f(\norm{\vk y})\td\vk y,
    \label{f_lower}
\end{align}
whereas for every $\vk x\in{\tt V}^{(k)}_{u,0}$,
\begin{align}
    f(\norm{\vk x})
    &\leqslant
    \int_{\vk y\in[\vk x]^{(k)}_{-}}
    f(\norm{\vk y})\td\vk y.
    \label{f_upper}
\end{align}
It follows from \eqref{f_upper} that
\begin{align}
    S^\star_l(u)
    \leqslant
    I_l(u),
    \label{S_star_leq_I}
\end{align}
and therefore
\begin{align}
    S_k(u)
    &=
    \sum_{l=1}^k
    \binom{k}{l}S^\star_l(u)
    \leqslant
    \sum_{l=1}^k
    \binom{k}{l}I_l(u).
    \label{S_upper}
\end{align}

For the lower bound, define
\begin{align*}
    {\tt T}^{(k)}_{u,l}
    :=
    \left\{
        \vk x\in\R^k:
        \norm{\vk x}\leqslant u,\
        \abs{\{i\in\sprod{k}:\abs{x_i}<1\}}=l
    \right\}.
\end{align*}
For $0\leqslant l<k$, the regions
$\smash{{\tt T}^{(k)}_{u,l}}$ are covered, up to their boundaries, by
the outward cubes based at $\smash{{\tt V}^{(k)}_{u,l}}$, with all $2^l$
possible sign choices for the zero coordinates. The remaining region,
where all coordinates have absolute value smaller than one, has
integral at most $2^k$. Hence \eqref{f_lower} gives
\begin{align*}
    I_k(u)
    &\leqslant
    2^k
    +
    \sum_{l=0}^{k-1}
    2^l
    \sum_{\vk x\in{\tt V}^{(k)}_{u,l}}
    f(\norm{\vk x}).
\end{align*}
Using \eqref{f_to_s}, this yields
\begin{align*}
    S_k(u)
    \geqslant
    I_k(u)
    -
    2^k
    -
    \sum_{l=1}^{k-1}
    (2^l-1)\binom{k}{l}S^\star_{k-l}(u).
\end{align*}
Together with \eqref{S_star_leq_I}, we obtain
\begin{align}
    S_k(u)
    \geqslant
    I_k(u)
    -
    2^k
    \left(
        1+
        \sum_{l=1}^{k-1}
        \binom{k}{l}I_l(u)
    \right).
    \label{S_lower}
\end{align}

Combining \eqref{S_upper} and \eqref{S_lower}, we have
\begin{align}
    I_k(u)
    -
    2^k
    \left(
        1+
        \sum_{l=1}^{k-1}\binom{k}{l}I_l(u)
    \right)
    \leqslant
    S_k(u)
    \leqslant
    \sum_{l=1}^k\binom{k}{l}I_l(u).
    \label{I_double_bound}
\end{align}
Taking $k=d$ and using $I_l(u)=o(I_d(u))$ for every $l<d$ gives
\begin{align*}
    \frac{S_d(u)}{I_d(u)}
    \longrightarrow1,
\end{align*}
which proves \eqref{S_sim_I}.
\QED

\medskip

The preceding proof also gives the following refinement, which will
be used repeatedly below.

\begin{corollary}\label{cor:sum_to_int_error}
Let $f:(0,\infty)\to[0,1]$ be non-negative and non-increasing. If $\mathrm{H}(u)\to\infty$ and $I_d(u)=O(\mathrm{H}(u))$, with
$I_d$ as in \eqref{I_k_def}, then
\begin{align}
    \sum_{\vk x\in{\tt V}_u}f(\norm{\vk x})
    -
    \nu_d\int_0^u r^{d-1}f(r)\td r
    =
    o(\mathrm{H}(u)).
    \label{sum_to_int_error}
\end{align}
\end{corollary}

If $I_d(u)\to\infty$, Lemma~\ref{lem:sum_to_int} gives
$S_d(u)-I_d(u)=o(I_d(u))$, and the claim follows from
$I_d(u)=O(\mathrm H(u))$.
If $I_d(u)$ remains bounded, then, for $u\ge1$ and $1\le j<d$,
\[
    I_j(u)
    \le \nu_j+\frac{\nu_j}{\nu_d}I_d(u).
\]
Hence \eqref{I_double_bound} implies that $S_d(u)$ also remains
bounded. Consequently,
\[
    S_d(u)-I_d(u)=O(1)=o(\mathrm H(u)),
\]
since $\mathrm H(u)\to\infty$. This proves the claim in both cases.

\subsection{Model I}

We first prove the asymptotic mean and variance in
Lemma~\ref{D_omega}. We then establish the Gaussian limit for a fixed
renewal state and use it to obtain finite-dimensional convergence.
Finally, we prove the tightness bound used in Theorem~\ref{main_clt}.

\medskip

\noindent\prooflem{D_omega}
We first consider \eqref{cond_exp}. By the definition of
$\smash{D_u^{(\omega)}(n)}$ and the fact that the labels have the same
distribution at every vertex and renewal epoch,
\begin{align*}
    \E{D_u^{(\omega)}(n)}
    &=
    \sum_{\vk x\in{\tt V}_u}
    \pk{
        U_{\vk 0,\vk x}(n)
        <
        \mathrm{P}_d\bigl(
            \norm{\vk x},\omega,W_{\vk x}(n)
        \bigr)
    }\\
    &=
    \sum_{\vk x\in{\tt V}_u}
    \E{
        \mathrm{P}_d\bigl(
            \norm{\vk x},\omega,W_{\vk 0}(0)
        \bigr)
    }.
\end{align*}
Assumption~\textbf{P2} implies that the corresponding radial integral
is $O(\mathrm{H}(u))$. Hence, by
Corollary~\ref{cor:sum_to_int_error},
\begin{align*}
    \frac{\E{D_u^{(\omega)}(n)}}
    {\nu_d\mathrm{H}(u)}
    &=
    \frac{1}{\mathrm{H}(u)}
    \int_0^u
    r^{d-1}
    \E{
        \mathrm{P}_d\bigl(
            r,\omega,W_{\vk 0}(0)
        \bigr)
    }\td r
    +
    o(1)\longrightarrow
    {\tt K}_\omega.
\end{align*}
This proves \eqref{cond_exp}.

We next verify \eqref{cond_var}. Put
$
    p_{\vk x}^{(\omega)}
    :=
    \E{
        \mathrm{P}_d\bigl(
            \norm{\vk x},\omega,W_{\vk 0}(0)
        \bigr)
    }.
$
Since the edge indicators are independent Bernoulli random variables,
\begin{align*}
    \Var{D_u^{(\omega)}(n)}
    &=
    \sum_{\vk x\in{\tt V}_u}
    p_{\vk x}^{(\omega)}
    \bigl(1-p_{\vk x}^{(\omega)}\bigr)=
    \E{D_u^{(\omega)}(n)}
    -
    \sum_{\vk x\in{\tt V}_u}
    \bigl(p_{\vk x}^{(\omega)}\bigr)^2.
\end{align*}
By Corollary~\ref{cor:sum_to_int_error},
\begin{align*}
    \frac{1}{\nu_d\mathrm{H}(u)}
    \sum_{\vk x\in{\tt V}_u}
    \bigl(p_{\vk x}^{(\omega)}\bigr)^2
    &=
    \frac{1}{\mathrm{H}(u)}
    \int_0^u
    r^{d-1}
    \left(
        \E{
            \mathrm{P}_d\bigl(
                r,\omega,W_{\vk 0}(0)
            \bigr)
        }
    \right)^2
    \td r
    +
    o(1)\longrightarrow
    {\tt M}_\omega.
\end{align*}
Combining this with \eqref{cond_exp} proves \eqref{cond_var}.
\QED

\medskip

\noindent\prooflem{normal_limit}
Fix $n\in\N_0$ and $\omega\in\mathbb S_\Theta$. If
${\tt K}_\omega={\tt M}_\omega$, then \eqref{cond_var} and
Chebyshev's inequality give
\begin{align*}
    \frac{
        D_u^{(\omega)}(n)-\E{D_u^{(\omega)}(n)}
    }
    {\sqrt{\nu_d\mathrm{H}(u)}}
    \longrightarrow0
\end{align*}
in probability, which is the claimed degenerate Gaussian limit.

Suppose now that ${\tt K}_\omega>{\tt M}_\omega$, and write
$\sigma_u^2:=\Var{D_u^{(\omega)}(n)}$. By \eqref{cond_var},
\begin{align*}
    \frac{\sigma_u^2}{\nu_d\mathrm{H}(u)}
    \longrightarrow
    {\tt K}_\omega-{\tt M}_\omega>0,
\end{align*}
so $\sigma_u^2\to\infty$. The random variable
$\smash{D_u^{(\omega)}(n)}$ is a sum of independent Bernoulli random
variables, and every centered summand is bounded in absolute value by
one. Hence Lindeberg's condition is automatically satisfied, and
Lindeberg's central limit theorem gives
\begin{align*}
    \frac{
        D_u^{(\omega)}(n)-\E{D_u^{(\omega)}(n)}
    }
    {\sigma_u}
    \xrightarrow{\mathrm d}
    N(0,1).
\end{align*}
Using \eqref{cond_var} once more,
\begin{align*}
    \frac{\sigma_u}
    {\sqrt{\nu_d\mathrm{H}(u)}}
    \longrightarrow
    \sqrt{{\tt K}_\omega-{\tt M}_\omega}.
\end{align*}
The claim now follows from Slutsky's theorem, since
$\smash{\xi_{{\tt K}_\omega-{\tt M}_\omega}(n)}$ has distribution
$N(0,{\tt K}_\omega-{\tt M}_\omega)$.
\QED

\medskip

\noindent\prooflem{FDD_gauss}
Fix $0\leqslant t_1<\cdots<t_k\leqslant T$. We condition on the
renewal indices
\[
    \bigl(J(t_1),\ldots,J(t_k)\bigr)
    =
    (n_1,\ldots,n_k).
\]
Let $m_1<\cdots<m_r$ be the distinct values among
$n_1,\ldots,n_k$, and put
$I_j:=\{i:n_i=m_j\}$ for $j=1,\ldots,r$. Conditional also on
$W_{\vk 0}(m_j)=\omega_j$, define
\begin{align*}
    Z_{u,j}
    :=
    \frac{
        D_u^{(\omega_j)}(m_j)
        -
        \E{D_u^{(\omega_j)}(m_j)}
    }
    {\sqrt{\nu_d\mathrm{H}(u)}},
    \qquad j=1,\ldots,r.
\end{align*}
Conditionally on the renewal indices and these origin
labels, we have almost surely
\[
    \widetilde\xi_u(t_i)=Z_{u,j}
    \quad\text{for all }i\in I_j,\qquad j=1,\ldots,r,
\]
since all times in a block use the same graph and centering. Moreover,
$Z_{u,1},\ldots,Z_{u,r}$ are independent, since they correspond to
distinct renewal epochs.

By Lemma~\ref{normal_limit}, for each $j$,
\begin{align*}
    Z_{u,j}
    \xrightarrow{\mathrm d}
    \xi_{{\tt K}_{\omega_j}-{\tt M}_{\omega_j}}(m_j).
\end{align*}
Independence therefore gives the joint convergence of
$(Z_{u,1},\ldots,Z_{u,r})$. It follows that, conditional on the
renewal indices and origin labels,
\begin{align*}
    \bigl(
        \widetilde\xi_u(t_1),\ldots,
        \widetilde\xi_u(t_k)
    \bigr)
    \xrightarrow{\mathrm d}
    \bigl(
        \xi_{{\tt K}_{\omega_{j(1)}}-{\tt M}_{\omega_{j(1)}}}
        (n_1),
        \ldots,
        \xi_{{\tt K}_{\omega_{j(k)}}-{\tt M}_{\omega_{j(k)}}}
        (n_k)
    \bigr),
\end{align*}
where $j(i)$ is determined by $i\in I_{j(i)}$.

Finally, integrate the corresponding conditional characteristic
functions with respect to the origin labels and the renewal indices.
They are bounded in absolute value by one, so dominated convergence
applies. Since $J_\star$ has the same law as $J$, and
$\smash{(W_\star(n))_{n\in\N_0}}$ has the same law as
$\smash{(W_{\vk 0}(n))_{n\in\N_0}}$, the resulting mixture is exactly
\begin{align*}
    \xi_{
        {\tt K}_{W_\star(J_\star(\cdot))}
        -
        {\tt M}_{W_\star(J_\star(\cdot))}
    }
    \bigl(J_\star(\cdot)\bigr).
\end{align*}
This proves the finite-dimensional convergence.
\QED

\medskip

\noindent\prooflem{tightness_lem}
By construction, if $J(s)=J(t)$, then
$\widetilde\xi_u(s)=\widetilde\xi_u(t)$. Hence, for
$0\leqslant r\leqslant s\leqslant t\leqslant T$,
\begin{align*}
    &\pk{
        \min\left(
            \abs{\widetilde\xi_u(s)-\widetilde\xi_u(r)},
            \abs{\widetilde\xi_u(t)-\widetilde\xi_u(s)}
        \right)
        \geqslant l
    }\\
    &\qquad\leqslant
    \pk{
        J(s)-J(r)\geqslant1,\,
        J(t)-J(s)\geqslant1
    }.
\end{align*}
Since $J(\cdot)$ has stationary independent increments,
\begin{align*}
     \pk{J(s)-J(r)\geqslant1,\,J(t)-J(s)\geqslant1} 
    &=
    \left(1-e^{-\mu(s-r)}\right)
    \left(1-e^{-\mu(t-s)}\right)\\
    &\leqslant
    \mu^2(s-r)(t-s)
    \leqslant
    \mu^2(t-r)^2.
\end{align*}
This proves the claim.
\QED

\subsection{Model II}

For Model~II, we first derive the asymptotic mean and covariance of
the degree process. We then use the Cramér--Wold device and a
Lindeberg argument to establish the finite-dimensional Gaussian limit.
Finally, we prove the fourth-moment bound used to obtain tightness.

\medskip

\noindent\prooflem{D_omega_2}
We first consider \eqref{cond_exp_2}. By stationarity,
\begin{align*}
    \E{\mathcal{D}^{(\omega)}_u(t)}
    &=
    \E{\mathcal{D}^{(\omega)}_u(0)}=
    \sum_{\vk x\in{\tt V}_u}
    \E{
        \mathrm{P}_d\bigl(
            \norm{\vk x},\omega,\mathcal{W}_{\vk x}
        \bigr)
    }.
\end{align*}
This is the same expression as in \eqref{cond_exp}, since
$\mathcal{W}_{\vk x}$ has the same distribution as
$W_{\vk x}(n)$. Hence \eqref{cond_exp_2} follows from
Lemma~\ref{D_omega}.

We next prove \eqref{cond_var_2}. For
$\vk x\in\mathbb Z^d\setminus\{\vk 0\}$, put
\[
    p_{\vk x}(y)
    :=
    \mathrm{P}_d(\norm{\vk x},\omega,y).
\]
Conditional on $\mathcal{W}_{\vk x}=y$, the process
$\smash{\mathcal{a}^{(\omega)}_{\vk 0,\vk x}(\cdot)}$ is a stationary
two-state Markov chain with mean $p_{\vk x}(y)$ and covariance
\begin{align*}
    p_{\vk x}(y)\bigl(1-p_{\vk x}(y)\bigr)
    e^{-\abs{t-s}}.
\end{align*}
Consequently,
\begin{align*}
    &\E{
        \mathcal{a}^{(\omega)}_{\vk 0,\vk x}(s)
        \mathcal{a}^{(\omega)}_{\vk 0,\vk x}(t)
        \mid \mathcal{W}_{\vk x}=y
    }=
    e^{-\abs{t-s}}p_{\vk x}(y)
    +
    \bigl(1-e^{-\abs{t-s}}\bigr)p_{\vk x}(y)^2.
\end{align*}
Averaging over $\mathcal{W}_{\vk x}$ and using independence across
$\vk x$ therefore gives
\begin{align*}
    &\operatorname{Cov}\left(
        \mathcal{D}^{(\omega)}_u(s),
        \mathcal{D}^{(\omega)}_u(t)
    \right)\\
    &\quad=
    e^{-\abs{t-s}}
    \sum_{\vk x\in{\tt V}_u}
    \E{
        \mathrm{P}_d(
            \norm{\vk x},\omega,\mathcal{W}_{\vk x}
        )
    }\\
    &\qquad+
    \bigl(1-e^{-\abs{t-s}}\bigr)
    \sum_{\vk x\in{\tt V}_u}
    \E{
        \mathrm{P}_d(
            \norm{\vk x},\omega,\mathcal{W}_{\vk x}
        )^2
    } -
    \sum_{\vk x\in{\tt V}_u}
    \left(
        \E{
            \mathrm{P}_d(
                \norm{\vk x},\omega,\mathcal{W}_{\vk x}
            )
        }
    \right)^2.
\end{align*}

By \eqref{cond_exp_2}, the first sum, divided by
$\nu_d\mathrm{H}(u)$, converges to ${\tt K}_\omega$. By
Remark~\ref{rem:M_limit} and
Corollary~\ref{cor:sum_to_int_error},
\begin{align*}
    \frac{1}{\nu_d\mathrm{H}(u)}
    \sum_{\vk x\in{\tt V}_u}
    \left(
        \E{
            \mathrm{P}_d(
                \norm{\vk x},\omega,\mathcal{W}_{\vk x}
            )
        }
    \right)^2
    \longrightarrow
    {\tt M}_\omega.
\end{align*}
Similarly, Assumption~\textbf{P3} and
Corollary~\ref{cor:sum_to_int_error} give
\begin{align*}
    \frac{1}{\nu_d\mathrm{H}(u)}
    \sum_{\vk x\in{\tt V}_u}
    \E{
        \mathrm{P}_d(
            \norm{\vk x},\omega,\mathcal{W}_{\vk x}
        )^2
    }
    \longrightarrow
    {\tt T}_\omega.
\end{align*}
Combining these three limits yields
\begin{align*}
    &\frac{
        \operatorname{Cov}\left(
            \mathcal{D}^{(\omega)}_u(s),
            \mathcal{D}^{(\omega)}_u(t)
        \right)
    }
    {\nu_d\mathrm{H}(u)} \longrightarrow
    {\tt T}_\omega-{\tt M}_\omega
    +
    \bigl({\tt K}_\omega-{\tt T}_\omega\bigr)
    e^{-\abs{t-s}},
\end{align*}
which proves \eqref{cond_var_2}.
\QED

\medskip

\noindent\prooflem{normal_limit_2}
Fix $n\in\N$, $t_1,\ldots,t_n\in[0,T]$, and
$\omega\in\mathbb S_\Theta$. By the Cramér--Wold device, it is enough
to consider an arbitrary $\vk q=(q_1,\ldots,q_n)\in\R^n$ and prove
\begin{align}
    &\sum_{i=1}^n q_i
    \frac{
        \mathcal{D}^{(\omega)}_u(t_i)
        -
        \E{\mathcal{D}^{(\omega)}_u(t_i)}
    }
    {\sqrt{\nu_d\mathrm{H}(u)}} \xrightarrow{\mathrm d}
    \sum_{i=1}^n q_i
    \left(
        \sqrt{{\tt T}_\omega-{\tt M}_\omega}\,\xi
        +
        \sqrt{{\tt K}_\omega-{\tt T}_\omega}\,\chi(t_i)
    \right).
    \label{C-W_claim}
\end{align}

For $\vk x\in\mathbb Z^d\setminus\{\vk 0\}$, define
\begin{align*}
    \mathcal{B}^{(\omega)}_{\vk x}
    :=
    \sum_{i=1}^n
    q_i\mathcal{a}^{(\omega)}_{\vk 0,\vk x}(t_i).
\end{align*}
Then
\begin{align*}
    &\sum_{i=1}^n q_i
    \left(
        \mathcal{D}^{(\omega)}_u(t_i)
        -
        \E{\mathcal{D}^{(\omega)}_u(t_i)}
    \right) =
    \sum_{\vk x\in{\tt V}_u}
    \left(
        \mathcal{B}^{(\omega)}_{\vk x}
        -
        \E{\mathcal{B}^{(\omega)}_{\vk x}}
    \right).
\end{align*}
For fixed $\omega$, the variables
$\smash{\mathcal{B}^{(\omega)}_{\vk x}}$ are independent across
$\vk x$ and satisfy
$\smash{\abs{\mathcal{B}^{(\omega)}_{\vk x}}
\leqslant\sum_{i=1}^n\abs{q_i}}$.

Let
\begin{align*}
    V(\vk q)
    :=
    \sum_{i,j=1}^n
    q_iq_j
    \left(
        {\tt T}_\omega-{\tt M}_\omega
        +
        \bigl({\tt K}_\omega-{\tt T}_\omega\bigr)
        e^{-\abs{t_i-t_j}}
    \right).
\end{align*}
By \eqref{cond_var_2},
\begin{align*}
    \frac{
        \Var{
            \sum_{\vk x\in{\tt V}_u}
            \mathcal{B}^{(\omega)}_{\vk x}
        }
    }
    {\nu_d\mathrm{H}(u)}
    \longrightarrow
    V(\vk q).
\end{align*}

If $V(\vk q)=0$, Chebyshev's inequality gives
\eqref{C-W_claim}. Suppose therefore that $V(\vk q)>0$. Since
$\mathrm{H}(u)\to\infty$, the variance of the unnormalised sum tends
to infinity. The summands are uniformly bounded, so Lindeberg's
condition is satisfied. Hence
\begin{align*}
    \frac{
        \sum_{\vk x\in{\tt V}_u}
        \left(
            \mathcal{B}^{(\omega)}_{\vk x}
            -
            \E{\mathcal{B}^{(\omega)}_{\vk x}}
        \right)
    }
    {
        \sqrt{
            \Var{
                \sum_{\vk x\in{\tt V}_u}
                \mathcal{B}^{(\omega)}_{\vk x}
            }
        }
    }
    \xrightarrow{\mathrm d}
    N(0,1).
\end{align*}
Together with the variance convergence above, Slutsky's theorem
implies that the left-hand side of \eqref{C-W_claim} converges to a
centered normal random variable with variance $V(\vk q)$.

Since $\xi$ is independent of $\chi$ and
$\operatorname{Cov}(\chi(s),\chi(t))=e^{-\abs{t-s}}$, the right-hand
side of \eqref{C-W_claim} is centered normal with the same variance
$V(\vk q)$. This proves \eqref{C-W_claim}, and the result follows from
the Cramér--Wold device.
\QED

\medskip

\noindent\prooflem{tightness_2}
Fix $\omega\in\mathbb S_\Theta$, $u>0$, and
$0\leqslant r<s<t\leqslant T$. Put
\[
    h:=s-r,\qquad
    k:=t-s,\qquad
    \delta_v:=1-e^{-v},
\]
and, for $\vk x\in\mathbb Z^d\setminus\{\vk 0\}$, define
\begin{align*}
    q_{\vk x}^{(\omega)}
    :=
    \E{
        \mathrm{P}_d(
            \norm{\vk x},\omega,\theta
        )
        \left(
            1-
            \mathrm{P}_d(
                \norm{\vk x},\omega,\theta
            )
        \right)
    }.
\end{align*}
Also write
\begin{align*}
    Y_{\vk x}
    &:=
    \mathcal{a}^{(\omega)}_{\vk 0,\vk x}(s)
    -
    \mathcal{a}^{(\omega)}_{\vk 0,\vk x}(r),\\
    Z_{\vk x}
    &:=
    \mathcal{a}^{(\omega)}_{\vk 0,\vk x}(t)
    -
    \mathcal{a}^{(\omega)}_{\vk 0,\vk x}(s).
\end{align*}

To compute the required moments, condition on
$\mathcal{W}_{\vk x}=\theta$ and put
$\pi=\mathrm{P}_d(\norm{\vk x},\omega,\theta)$. The corresponding
edge process is a stationary two-state Markov chain with transition
probabilities
\begin{align*}
    P_v(i,j)
    =
    e^{-v}\mathbb I_{\{i=j\}}
    +
    (1-e^{-v})\pi_j,
    \qquad
    \pi_1=\pi,\quad \pi_0=1-\pi.
\end{align*}
A direct calculation gives
\begin{align*}
    \E{Y_{\vk x}}
    &=
    \E{Z_{\vk x}}
    =
    0,\\
    \E{Y_{\vk x}^2}
    &=
    2q_{\vk x}^{(\omega)}\delta_h,
    \qquad
    \E{Z_{\vk x}^2}
    =
    2q_{\vk x}^{(\omega)}\delta_k,\\
    \E{Y_{\vk x}Z_{\vk x}}
    &=
    -q_{\vk x}^{(\omega)}\delta_h\delta_k,\\
    \E{Y_{\vk x}^2Z_{\vk x}^2}
    &=
    q_{\vk x}^{(\omega)}\delta_h\delta_k.
\end{align*}

For convenience, put
\begin{align*}
    p_{\vk x}^{(\omega)}(v)
    :=
    2q_{\vk x}^{(\omega)}\delta_v.
\end{align*}
Since the edge processes are independent across $\vk x$, expanding
the product of the two squared degree increments and using the
zero-mean property gives
\begin{align*}
    &\E{
        \left(
            \mathcal{D}^{(\omega)}_u(s)
            -
            \mathcal{D}^{(\omega)}_u(r)
        \right)^2
        \left(
            \mathcal{D}^{(\omega)}_u(t)
            -
            \mathcal{D}^{(\omega)}_u(s)
        \right)^2
    }\\
    &\quad=
    \sum_{\substack{\vk x,\vk y\in{\tt V}_u\\\vk x\neq\vk y}}
    p_{\vk x}^{(\omega)}(h)
    p_{\vk y}^{(\omega)}(k) +
    2\delta_h^2\delta_k^2
    \sum_{\substack{\vk x,\vk y\in{\tt V}_u\\\vk x\neq\vk y}}
    q_{\vk x}^{(\omega)}
    q_{\vk y}^{(\omega)}
    +
    \delta_h\delta_k
    \sum_{\vk x\in{\tt V}_u}
    q_{\vk x}^{(\omega)}.
\end{align*}

Recall that
$f_\omega(r)=\E{\mathrm{P}_d(r,\omega,\theta)}$. Since
$q_{\vk x}^{(\omega)}\leqslant f_\omega(\norm{\vk x})$,
$\delta_h\leqslant h$, and $\delta_k\leqslant k$, it follows that
\begin{align}
    &\E{
        \left(
            \mathcal{D}^{(\omega)}_u(s)
            -
            \mathcal{D}^{(\omega)}_u(r)
        \right)^2
        \left(
            \mathcal{D}^{(\omega)}_u(t)
            -
            \mathcal{D}^{(\omega)}_u(s)
        \right)^2
    }\notag\\
    &\qquad\leqslant
    \bigl(6S_d(u)^2+S_d(u)\bigr)hk,
    \label{tightness_intermediate}
\end{align}
where $S_d(u)$ is defined in \eqref{S_k_def} with $f=f_\omega$.

Put
\[
    a_u:=\nu_d\mathrm H(u),
    \qquad
    m_u^{(\omega)}
    :=\E{\mathcal D_u^{(\omega)}(0)}
    =S_d(u).
\]
By Lemma~\ref{D_omega_2}, under Assumptions~\textbf{P1}
and~\textbf{P2},
\[
    \frac{m_u^{(\omega)}}{a_u}
    \longrightarrow {\tt K}_\omega<\infty,
    \qquad a_u\longrightarrow\infty.
\]
For each fixed $\omega$, choose $u_\omega$ sufficiently large that
\[
    a_u\ge1,
    \qquad
    \frac{m_u^{(\omega)}}{a_u}\le1+{\tt K}_\omega,
    \qquad u\ge u_\omega.
\]
Consequently, for $u\ge u_\omega$,
\begin{align*}
    \frac{6(m_u^{(\omega)})^2+m_u^{(\omega)}}{a_u^2}
    &=
    6\left(\frac{m_u^{(\omega)}}{a_u}\right)^2
    +\frac{m_u^{(\omega)}/a_u}{a_u}\\
    &\le
    6(1+{\tt K}_\omega)^2+(1+{\tt K}_\omega)\\
    &\le
    7(1+{\tt K}_\omega)^2.
\end{align*}
Combining this estimate with \eqref{tightness_intermediate}
proves the lemma.
\QED
 
\subsection{Verification of the assumptions for the examples}
We conclude by verifying the assumptions used in the examples of
Section~\ref{sec:examples}. We first give a simple criterion ensuring
${\tt M}_\omega=0$; this avoids repeating the same argument in
several examples.

\begin{lem}\label{P3_lem}
Suppose that Assumption~\textbf{P2} holds and that,
for $\Theta$-almost every $\omega\in\mathbb S_\Theta$,
\[
    \E{\mathrm P_d(r,\omega,\theta)}
    \longrightarrow0
    \qquad\text{as }r\to\infty.
\]
Then ${\tt M}_\omega=0$ for $\Theta$-almost every
$\omega\in\mathbb S_\Theta$.
\end{lem}

\medskip

\noindent\prooflem{P3_lem}
The hypothesis gives $\ell_\omega=0$, so
${\tt M}_\omega=\ell_\omega{\tt K}_\omega=0$.
\QED

\medskip

\noindent\proofExamp{ex_1}
Assumption~\textbf{P1} holds by construction. We first verify
Assumption~\textbf{P2}. Since $\theta$ has a Pareto distribution with
parameter $\tau$,
\begin{align*}
    &\int_0^u
    r^{d-1}
    \E{\mathrm P_d(r,\omega,\theta)}
    \td r =
    \tau u^d
    \int_0^1\int_1^\infty
    r^{d-1}
    \left(
        1-
        e^{-\lambda\omega y/(ur)^\alpha}
    \right)
    y^{-\tau-1}
    \td y\td r.
\end{align*}
For every $r,y>0$,
\begin{align}
    u^\alpha
    \left(
        1-e^{-\lambda\omega y/(ur)^\alpha}
    \right)
    \nearrow
    \lambda\omega y r^{-\alpha}.
    \label{ex1_mon_conv}
\end{align}
Thus, if $\alpha<d$ and $\tau>1$, the monotone convergence theorem
gives
\begin{align*}
    \int_0^u
    r^{d-1}
    \E{\mathrm P_d(r,\omega,\theta)}
    \td r
    &\sim
    \tau\lambda\omega u^{d-\alpha}
    \int_0^1 r^{d-\alpha-1}\td r
    \int_1^\infty y^{-\tau}\td y\\
    &=
    \frac{\tau\lambda\omega}
    {(\tau-1)(d-\alpha)}
    u^{d-\alpha}.
\end{align*}
Hence Assumption~\textbf{P2} holds with
\begin{align*}
    \mathrm H(u)
    &=
    u^{d-\alpha},
    \qquad
    {\tt K}_\omega
    =
    \frac{\tau\lambda\omega}
    {(\tau-1)(d-\alpha)}.
\end{align*}

Moreover, using $1-e^{-x}\leqslant x$,
\begin{align*}
    \E{\mathrm P_d(r,\omega,\theta)}
    \leqslant
    \frac{\lambda\omega}{r^\alpha}\E{\theta}
    =
    \frac{\tau\lambda\omega}
    {(\tau-1)r^\alpha},
\end{align*}
and therefore
$\E{\mathrm P_d(r,\omega,\theta)}\to0$ as $r\to\infty$.
Lemma~\ref{P3_lem} gives ${\tt M}_\omega=0$.

We next verify Assumption~\textbf{P3}. Since
$(1-e^{-x})^2\leqslant\min(x^2,1)$, for
$r>(\lambda\omega)^{1/\alpha}$,
\begin{align*}
    \E{
        \bigl(\mathrm P_d(r,\omega,\theta)\bigr)^2
    }
    &\leqslant
    \frac{\tau\lambda^2\omega^2}{r^{2\alpha}}
    \int_1^{r^\alpha/(\lambda\omega)}
    y^{1-\tau}\td y
    +
    \left(
        \frac{\lambda\omega}{r^\alpha}
    \right)^\tau.
\end{align*}
Choose $\varepsilon\in(0,\min\{1,\tau-1\})$. Then
\begin{align*}
    \int_1^{r^\alpha/(\lambda\omega)}
    y^{1-\tau}\td y
    &\leqslant
    \frac{
        r^{\alpha(1-\varepsilon)}
    }
    {
        (\lambda\omega)^{1-\varepsilon}
        (\tau-1-\varepsilon)
    }.
\end{align*}
Consequently,
\begin{align*}
    \E{
        \bigl(\mathrm P_d(r,\omega,\theta)\bigr)^2
    }
    =
    O\left(
        r^{-\alpha(1+\varepsilon)}
        +
        r^{-\alpha\tau}
    \right),
\end{align*}
and hence
\begin{align*}
    \int_0^u
    r^{d-1}
    \E{
        \bigl(\mathrm P_d(r,\omega,\theta)\bigr)^2
    }
    \td r
    =
    o(u^{d-\alpha}).
\end{align*}
Thus Assumption~\textbf{P3} holds with ${\tt T}_\omega=0$. It remains to consider $0<\tau\leq 1$ and $\alpha\tau<d$.
Fix $\omega\geq 1$ and put $z=\lambda\omega r^{-\alpha}$.
By Tonelli's theorem and the Pareto tail formula,
\begin{align*}
  f_\omega(r)
  &=\E{1-e^{-z\theta}}\\
  &=z\int_0^\infty e^{-zy}
      \mathbb P(\theta>y)\,\td y\\
  &=1-e^{-z}
    +z^\tau\int_z^\infty e^{-x}x^{-\tau}\,\td x.
\end{align*}
As $z\downarrow 0$, the last integral tends to
$\Gamma(1-\tau)$ if $0<\tau<1$.
If $\tau=1$, it equals $\log(1/z)+O(1)$,
since $(e^{-x}-1)/x$ is bounded on $(0,1]$.
Consequently, as $r\to\infty$,
\[
  f_\omega(r)\sim
  \begin{cases}
    \Gamma(1-\tau)(\lambda\omega)^\tau r^{-\alpha\tau},
       & 0<\tau<1,\\
    \alpha\lambda\omega r^{-\alpha}\log r, & \tau=1.
  \end{cases}
\]
Multiplying by $r^{d-1}$ and integrating gives
Assumption~\textbf{P2} with $\mathrm H$ and
${\tt K}_\omega$ as stated.
Indeed, for $\tau=1$ we have $d>\alpha$ and
\[
  \int_1^u r^{d-\alpha-1}\log r\,\td r
  \sim \frac{u^{d-\alpha}\log u}{d-\alpha}.
\]
Since $f_\omega(r)\to 0$, Remark~\ref{rem:M_limit}
gives ${\tt M}_\omega=0$.

Finally, $(1-e^{-x})^2=2(1-e^{-x})-(1-e^{-2x})$
implies
\[
  \E{\mathrm P_d(r,\omega,\theta)^2}
  =2f_\omega(r)-f_{2\omega}(r).
\]
Applying Assumption~\textbf{P2} at $\omega$ and $2\omega$
proves Assumption~\textbf{P3} with
\[
  {\tt T}_\omega
  =2{\tt K}_\omega-{\tt K}_{2\omega}
  =(2-2^\tau){\tt K}_\omega.
\]
In particular, at $\tau=1$ the leading terms cancel and
${\tt T}_\omega=0$.
\QED

\medskip

\noindent\proofExamp{ex_2}
Again, Assumption~\textbf{P1} holds by construction. For $\tau >1$ and
$r\geqslant(\lambda\omega)^{1/\alpha}$,
\begin{align}
    \E{\mathrm P_d(r,\omega,\theta)}
    &=
    \tau
    \int_1^\infty
    \min\left(
        \frac{\lambda\omega y}{r^\alpha},1
    \right)
    y^{-\tau-1}\td y\notag\\
    &=
    \frac{\tau\lambda\omega}
    {(\tau-1)r^\alpha}
    -
    \frac{(\lambda\omega)^\tau}
    {(\tau-1)r^{\alpha\tau}}.
    \label{ex2_exp_form}
\end{align}
Therefore, if $\alpha<d$ and $\tau>1$,
\begin{align*}
    \int_0^u
    r^{d-1}
    \E{\mathrm P_d(r,\omega,\theta)}
    \td r
    \sim
    \frac{\tau\lambda\omega}
    {(\tau-1)(d-\alpha)}
    u^{d-\alpha}.
\end{align*}
Thus Assumption~\textbf{P2} holds with
\begin{align*}
    \mathrm H(u)
    &=
    u^{d-\alpha},
    \qquad
    {\tt K}_\omega
    =
    \frac{\tau\lambda\omega}
    {(\tau-1)(d-\alpha)}.
\end{align*}

Equation~\eqref{ex2_exp_form} also shows that
$\E{\mathrm P_d(r,\omega,\theta)}\to0$, so
Lemma~\ref{P3_lem} gives ${\tt M}_\omega=0$.

For Assumption~\textbf{P3}, observe that
\begin{align*}
    \bigl(\mathrm P_d(r,\omega,\theta)\bigr)^2
    &=
    \min\left(
        \frac{\lambda^2\omega^2\theta^2}{r^{2\alpha}},1
    \right).
\end{align*}
The same estimate as in the proof of Example~\ref{ex_1} therefore
gives
\begin{align*}
    \int_0^u
    r^{d-1}
    \E{
        \bigl(\mathrm P_d(r,\omega,\theta)\bigr)^2
    }
    \td r
    =
    o(u^{d-\alpha}),
\end{align*}
so Assumption~\textbf{P3} holds with ${\tt T}_\omega=0$.
\QED

\medskip

\noindent\proofExamp{ex_3}
Assumption~\textbf{P1} holds by construction. Since $\theta$ is
uniformly distributed on $(0,1]$, for fixed
$\omega\in\mathbb S_\Theta$,
\begin{align}
    \E{\mathrm P_d(r,\omega,\theta)}
    &=
    \begin{cases}
        1,
        & r\leqslant\omega^{-1/\beta},\\[1mm]
        r^{-\beta},
        & r>\omega^{-1/\beta}.
    \end{cases}
    \label{ex3_exp_form}
\end{align}
Hence, for $d>\beta$ and $u\geqslant\omega^{-1/\beta}$,
\begin{align}
    \int_0^u
    r^{d-1}
    \E{\mathrm P_d(r,\omega,\theta)}
    \td r
    &=
    \frac{\omega^{-d/\beta}}{d}
    +
    \frac{u^{d-\beta}}{d-\beta}
    -
    \frac{
        \omega^{-(d-\beta)/\beta}
    }{d-\beta}  \sim
    \frac{1}{d-\beta}u^{d-\beta}.
    \label{ex3_exp_asympt}
\end{align}
Thus Assumption~\textbf{P2} holds with
\begin{align*}
    \mathrm H(u)
    &=
    u^{d-\beta},
    \qquad
    {\tt K}_\omega
    =
    \frac{1}{d-\beta}.
\end{align*}
Since \eqref{ex3_exp_form} tends to zero as $r\to\infty$,
Lemma~\ref{P3_lem} gives ${\tt M}_\omega=0$.
Moreover,
$\mathrm P_d^2=\mathrm P_d$, so
\eqref{ex3_exp_asympt} also gives Assumption~\textbf{P3} with
\begin{align*}
    {\tt T}_\omega
    =
    \frac{1}{d-\beta}.
\end{align*}
\QED

\medskip

\noindent\proofExamp{ex_4}
Assumption~\textbf{P1} holds by construction. We first determine the
asymptotic mean connection probability. Since $\theta$ has a Pareto
distribution with parameter $\tau$,
\begin{align*}
    \E{\mathrm P_d(r,\omega,\theta)}
    &=
    \tau\int_1^\omega
    \min\left(
        \frac{y^\alpha\omega^\beta}{r^\gamma},1
    \right)
    y^{-\tau-1}\td y +
    \tau\int_\omega^\infty
    \min\left(
        \frac{\omega^\alpha y^\beta}{r^\gamma},1
    \right)
    y^{-\tau-1}\td y.
\end{align*}

For $r\leqslant\omega^{\beta/\gamma}$,
\begin{align}
    \E{\mathrm P_d(r,\omega,\theta)}
    =
    1.
    \label{ex4_exp_form_1}
\end{align}
For
$r\in(\omega^{\beta/\gamma},
\omega^{(\alpha+\beta)/\gamma}]$, if $\alpha\neq\tau$,
\begin{align}
    \E{\mathrm P_d(r,\omega,\theta)}
    &=
    \frac{
        \alpha\omega^{\beta\tau/\alpha}
    }
    {
        (\alpha-\tau)r^{\gamma\tau/\alpha}
    }
    -
    \frac{
        \tau\omega^\beta
    }
    {
        (\alpha-\tau)r^\gamma
    },
    \label{ex4_exp_form_2}
\end{align}
whereas for $\alpha=\tau$,
\begin{align}
    \E{\mathrm P_d(r,\omega,\theta)}
    &=
    \frac{\omega^\beta}{r^\gamma}
    \left(
        \gamma\ln r-\beta\ln\omega+1
    \right).
    \label{ex4_exp_form_2_log}
\end{align}

For $r>\omega^{(\alpha+\beta)/\gamma}$ and $\tau \notin \{\alpha, \beta\}$,
\begin{align}
    \E{\mathrm P_d(r,\omega,\theta)}
    &=
    \frac{
        \tau\omega^\beta
        \left(
            (\beta-\alpha)\omega^{\alpha-\tau}
            -\beta+\tau
        \right)
    }
    {
        (\beta-\tau)(\alpha-\tau)r^\gamma
    }
    +
    \frac{
        \beta\omega^{\alpha\tau/\beta}
    }
    {
        (\beta-\tau)r^{\tau\gamma/\beta}
    }.
    \label{ex4_exp_form_3}
\end{align}
If $\alpha=\tau \neq \beta$, the corresponding expression is
\begin{align}
    \E{\mathrm P_d(r,\omega,\theta)}
    &=
    \frac{\tau\omega^\beta}{r^\gamma}
    \left(
        \ln\omega+\frac{1}{\tau-\beta}
    \right)
    +
    \frac{
        \beta\omega^{\tau^2/\beta}
    }
    {
        (\beta-\tau)r^{\tau\gamma/\beta}
    }.
    \label{ex4_exp_form_3_log}
\end{align}

These formulas immediately identify the dominant term. If
$\tau<\beta$ and $d>\tau\gamma/\beta$, then
$\tau\gamma/\beta<\gamma$, and hence
\begin{align*}
    \int_0^u
    r^{d-1}
    \E{\mathrm P_d(r,\omega,\theta)}
    \td r
    &\sim
    \frac{
        \beta\omega^{\alpha\tau/\beta}
    }
    {
        (\beta-\tau)
        (d-\tau\gamma/\beta)
    }
    u^{d-\tau\gamma/\beta}.
\end{align*}
Thus Assumption~\textbf{P2} holds with
\begin{align*}
    \mathrm H(u)
    &=
    u^{d-\tau\gamma/\beta},
    \qquad
    {\tt K}_\omega
    =
    \frac{
        \beta\omega^{\alpha\tau/\beta}
    }
    {
        (\beta-\tau)
        (d-\tau\gamma/\beta)
    }.
\end{align*}

If $\tau>\beta$ and $d>\gamma$, then
$\gamma<\tau\gamma/\beta$, so the $r^{-\gamma}$ term dominates.
Consequently, Assumption~\textbf{P2} holds with
$\mathrm H(u)=u^{d-\gamma}$ and
\begin{align*}
    {\tt K}_\omega
    =
    \begin{cases}
    \displaystyle
    \frac{
        \tau\omega^\beta
        \left(
            (\beta-\alpha)\omega^{\alpha-\tau}
            -\beta+\tau
        \right)
    }
    {
        (\beta-\tau)(\alpha-\tau)(d-\gamma)
    },
    & \alpha\neq\tau,\\[4mm]
    \displaystyle
    \frac{\tau\omega^\beta}{d-\gamma}
    \left(
        \ln\omega+\frac{1}{\tau-\beta}
    \right),
    & \alpha=\tau.
    \end{cases}
\end{align*}
In both regimes,
$\E{\mathrm P_d(r,\omega,\theta)}\to0$ as $r\to\infty$.
Lemma~\ref{P3_lem} therefore gives ${\tt M}_\omega=0$.

We next verify Assumption~\textbf{P3}. Since
\begin{align*}
    \bigl(\mathrm P_d(r,\omega,\theta)\bigr)^2
    &=
    \min\left(
        \frac{
            \min(\omega,\theta)^{2\alpha}
            \max(\omega,\theta)^{2\beta}
        }
        {r^{2\gamma}},
        1
    \right),
\end{align*}
the preceding calculation applies with
$(\alpha,\beta,\gamma)$ replaced by
$(2\alpha,2\beta,2\gamma)$. If $\tau<\beta$ and
$d>\tau\gamma/\beta$, this gives
\begin{align*}
    \int_0^u
    r^{d-1}
    \E{
        \bigl(\mathrm P_d(r,\omega,\theta)\bigr)^2
    }
    \td r
    &\sim
    \frac{
        2\beta\omega^{\alpha\tau/\beta}
    }
    {
        (2\beta-\tau)
        (d-\tau\gamma/\beta)
    }
    u^{d-\tau\gamma/\beta}.
\end{align*}
Hence Assumption~\textbf{P3} holds with
\begin{align*}
    {\tt T}_\omega
    =
    \frac{
        2\beta\omega^{\alpha\tau/\beta}
    }
    {
        (2\beta-\tau)
        (d-\tau\gamma/\beta)
    }.
\end{align*}

If $\tau>\beta$ and $d>\gamma$, put
$b_r=(r^\gamma/\omega^\alpha)^{1/\beta}$.
For sufficiently large $r$, splitting the integral at
$\omega$ and $b_r$ gives
\begin{align*}
    \E{(\mathrm P_d(r,\omega,\theta))^2}
    &=
    O(r^{-2\gamma})
    +\frac{\tau\omega^{2\alpha}}{r^{2\gamma}}
    \int_\omega^{b_r} y^{2\beta-\tau-1}\td y
    +b_r^{-\tau}\\
    &=
    \begin{cases}
        O(r^{-\tau\gamma/\beta}),
        & \beta<\tau<2\beta,\\
        O(r^{-2\gamma}\log r),
        & \tau=2\beta,\\
        O(r^{-2\gamma}),
        & \tau>2\beta.
    \end{cases}
\end{align*}
In all three cases, this is $o(r^{-\gamma})$.
Therefore
\begin{align*}
    \int_0^u
    r^{d-1}
    \E{
        \bigl(\mathrm P_d(r,\omega,\theta)\bigr)^2
    }
    \td r
    =
    o(u^{d-\gamma}),
\end{align*}
and Assumption~\textbf{P3} holds with ${\tt T}_\omega=0$.
\QED

\vskip20pt

\noindent {\bf AI statement.} The initial manuscript and mathematical calculations were developed without the use of AI tools. ChatGPT (Astra 6.3) was subsequently used to check for typographical and mathematical errors and assist with local corrections. 

\vskip20pt

\noindent {\bf Acknowledgments.} The research of Kriukov, Mandjes and Otto was supported by European Union under the EU Horizon 2020 Research and Innovation Program under the Marie Sk\l{}odowska-Curie Grant Agreement, grant no.\ 101034253, and by the NWO Gravitation project NETWORKS under grant agreement no.\ 024.002.003.\includegraphics[height=0.8em]{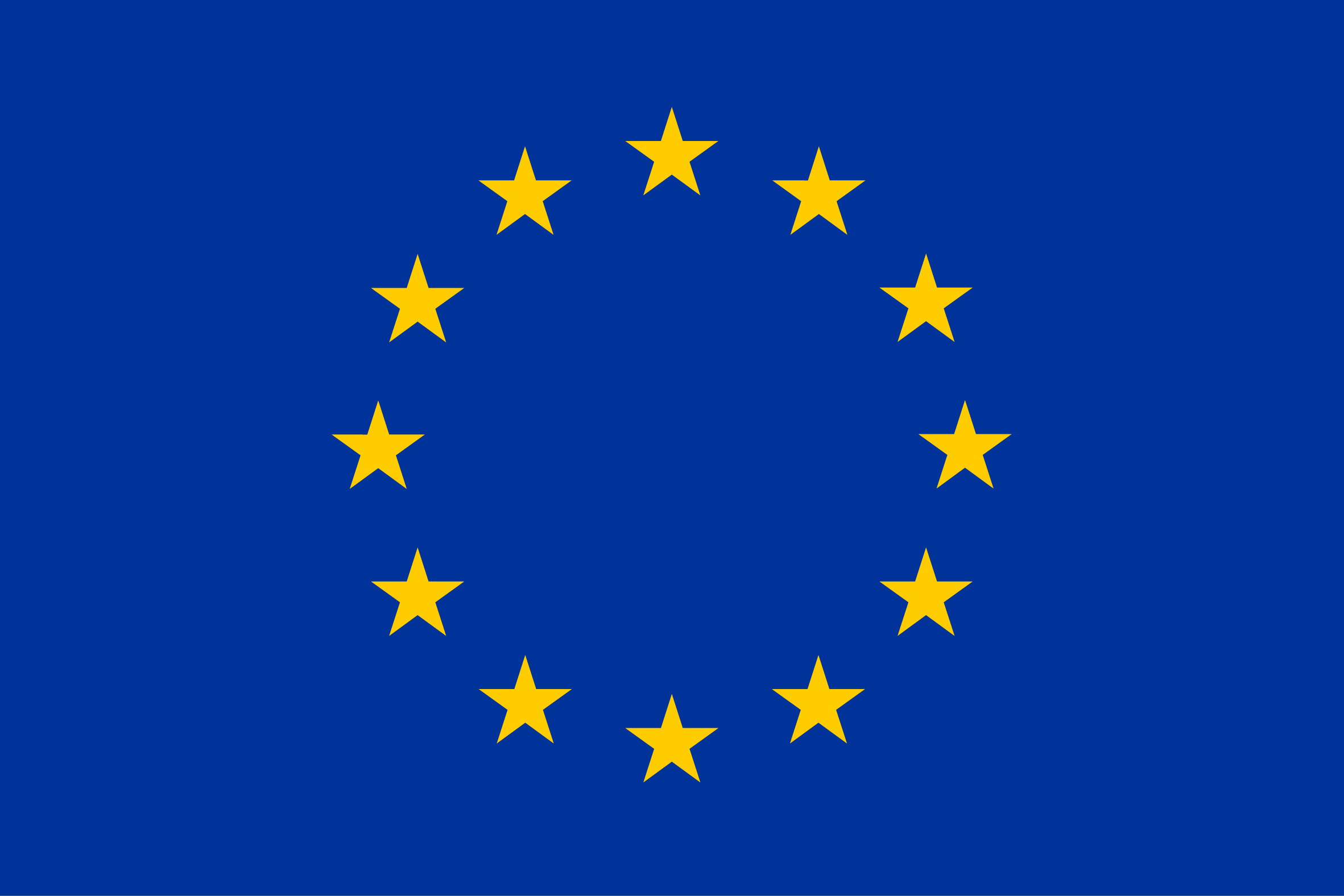}

{\small 
\bibliographystyle{abbrvnat}
\bibliography{reference.bib}
}

\bigskip

\end{document}